%% file: badia_martin_2026.tex
\pdfoutput=1
\documentclass[oneside,reqno,11pt,a4paper]{amsart}
\usepackage[T1]{fontenc}
\usepackage[utf8]{inputenc}
\usepackage[margin=2.4cm]{geometry}
\usepackage{amsmath,amsfonts,amsbsy,amssymb,amscd,amsthm}
\usepackage[usenames,dvipsnames,svgnames]{xcolor}
\usepackage[ruled]{algorithm2e}
\usepackage{graphicx}
\usepackage{caption}
\usepackage{subcaption}
\usepackage{doi}
\usepackage[foot]{amsaddr}
\usepackage{makecell}
\usepackage{enumitem}
\usepackage{acronym}
\usepackage{url}
\usepackage{stmaryrd}
\usepackage{newtxtext}
\usepackage{newtxmath}
\usepackage{microtype}
\usepackage{booktabs}
\usepackage{multirow}
\usepackage[backend=biber,
sorting=none,
defernumbers=false,
maxbibnames=5,
style=numeric-comp,
isbn=false,
bibencoding=utf8,
safeinputenc,
url=false,
doi=true,
eprint=false,
giveninits=true]{biblatex}
\usepackage{hyperref}

\acrodef{ANUMAS}{ANU Merit Allocation Scheme}
\acrodef{BFGS}{Broyden--Fletcher--Goldfarb--Shanno}
\acrodef{FEINN}{finite element interpolated neural network}
\acrodef{FEM}{finite element method}
\acrodef{NCI}{National Computational Infrastructure}
\acrodef{NCMAS}{National Computational Merit Allocation Scheme}
\acrodef{PCG}{preconditioned conjugate gradient}
\acrodef{PDE}{partial differential equation}
\acrodef{PINN}{physics-informed neural network}
\acrodef{SSBroyden}{self-scaled Broyden}
\hypersetup{
breaklinks=true,
bookmarksopen=true,
pdftitle={A two-level Gauss--Newton method for the distributed neural approximation of partial differential equations},
pdfauthor={Santiago Badia and Alberto F. Mart{\'{\i}}n},
colorlinks=true,
linkcolor=blue,
citecolor=blue,
filecolor=black,
urlcolor=blue
}

\numberwithin{equation}{section}

\newtheorem{theorem}{Theorem}[section]
\newtheorem{lemma}[theorem]{Lemma}
\newtheorem{proposition}[theorem]{Proposition}

\theoremstyle{definition}
\newtheorem{definition}[theorem]{Definition}
\theoremstyle{remark}
\newtheorem{remark}[theorem]{Remark}

\definecolor{changegreen}{HTML}{1A7F37}
\definecolor{metricorange}{HTML}{C05A00}

\graphicspath{{./}}
\begin{document}

\title[Two-level Gauss--Newton for distributed neural PDE approximation]{A two-level Gauss--Newton method for the distributed neural approximation of partial differential equations}
\author{Santiago Badia$^{1}$}
\email{santiago.badia@monash.edu}
\author{Alberto F. Mart\'{\i}n$^{2,*}$}
\email{alberto.f.martin@anu.edu.au}
\address{$^1$ School of Mathematics, Monash University, Clayton, Victoria 3800, Australia.}
\address{$^2$ School of Computing, The Australian National University, Canberra ACT 2600, Australia.}
\address{$^*$ Corresponding author.}

\begin{abstract}
Neural networks hold great promise as nonlinear approximations for partial differential equations, but still lag behind traditional linear discretisations. A major bottleneck is training, a non-convex and highly ill-conditioned optimisation problem. Gauss--Newton and natural gradient methods are accurate, but solve at every iteration a symmetric positive semidefinite system, severely ill-conditioned on its range and dense for a single network. We address this bottleneck with domain decomposition, for weak-form losses like Ritz energies and residual dual norms. A sum of local networks on overlapping subdomains, weighted by a partition of unity, makes the Gauss--Newton matrix block-sparse. Conjugate gradients solve this system with a two-level preconditioner in parameter space, its coarse space spanned by preimages of the partition of unity. For symmetric coercive problems, we bound the preconditioned condition number independently of the number of subdomains and parameters, up to two local tangent-space constants. Weak scalability tests with finite element interpolated neural networks on 2D Poisson and convection--diffusion--reaction problems reach 3072 processes on the Gadi supercomputer, 4.9 million degrees of freedom and 125,952 parameters (463,872 with two hidden layers). About 20 conjugate gradient iterations suffice for any number of subdomains, mesh resolution and depth, and a Gauss--Newton iteration takes 0.15 seconds on the Poisson problem with one hidden layer. With at most two hidden layers of 10 neurons, the $H^{1}$ error decays approximately as $h^{2}$, against $h$ for bilinear finite elements, a thousandfold reduction on the largest problem. The method outperforms the quasi-Newton methods BFGS and SSBroyden in accuracy, cost and scalability.
\end{abstract}


\maketitle

\input{sections/00_introduction.tex}

\input{sections/01_gauss_newton.tex}

\input{sections/02_deflation.tex}

\input{sections/03_distributed.tex}

\input{sections/04_realisation.tex}

\input{sections/05_experiments.tex}

\input{sections/06_conclusions.tex}

\section*{Acknowledgments}
This research was partially funded by the Australian Government through the Australian Research Council (project number DP220103160). This work was also supported by computational resources provided by the Australian Government through \ac{NCI} under the \ac{NCMAS} and the \ac{ANUMAS}.

\input{sections/appendix_regularity.tex}

\section*{Declaration of generative AI and AI-assisted technologies in the writing process}
During the preparation of this work the authors used Claude (Anthropic) to draft and edit
parts of the text, to check the consistency of the text with the numerical results, and
to search for and verify references.
After using this tool, the authors reviewed and edited the content as needed and take full
responsibility for the content of the publication.

\printbibliography

\typeout{get arXiv to do 4 passes: Label(s) may have changed. Rerun}
\end{document}

%% file: sections/00_introduction.tex
\section{Introduction}\label{sec:intro}
Neural network approximations of \acp{PDE} have attracted
considerable attention \cite{Karniadakis2021} as an alternative to traditional methods, such as
the \ac{FEM} \cite{Ern2021}. The network is trained by minimising a loss built from the \ac{PDE}, such as the
strong residual at collocation points in \acp{PINN}
\cite{Raissi2019}, the residual tested against a finite-dimensional space in variational \acp{PINN}
\cite{Kharazmi2019,Berrone2022}, or the energy in the Deep Ritz method \cite{E2018}. These methods are
promising because neural networks are genuinely nonlinear approximations \cite{DeVore2021},
similar to free-knot B-splines \cite{DeVore1998}, which adapt during training to features of
the solution such as sharp gradients, discontinuities or multiple scales. Despite this
promise, \emph{for forward problems}, neural \ac{PDE} solvers are not yet competitive with \ac{FEM}. \ac{FEM} rests on a mature theory \cite{Ern2021,Liu2022}
and on fast and scalable solvers able to efficiently exploit the largest supercomputers \cite{Badia2016,Drzisga2017}.

The lack of robustness and high computational demands of neural \ac{PDE} solvers are at the root
of the gap. The main challenges are the imposition of essential boundary conditions, the
numerical integration of the loss, the design of a loss that controls the error, and the
optimisation of a non-convex and ill-conditioned loss \cite{Wang2022,Muller2024}. Essential
boundary conditions are imposed either by penalty terms, which hamper training \cite{Chen2020}, or
by functions that vanish on the boundary, which are hard to construct for complex geometries
\cite{Sukumar2022,Berrone2023}. Standard integration techniques, such as Monte Carlo sampling,
can yield incorrect gradients \cite{Berrone2022,Magueresse2024}, and the losses of \acp{PINN} and
variational \acp{PINN} do not control the error in general \cite{Rojas2024,Badia2024}. Robust
variational \acp{PINN} \cite{Rojas2024} and \acp{FEINN}
\cite{Badia2024} minimise instead the dual norm of the residual, which is equivalent to the error.
\acp{FEINN} also interpolate the network onto a finite element space, which imposes the boundary
conditions at the nodes and reduces integration to that of finite element functions. They
have been extended to compatible \cite{Badia2024compatible}, adaptive \cite{Badia2025adaptive} and
unfitted \cite{Li2026unfitted} finite element spaces. In this work, we build on \acp{FEINN} and address the
optimisation challenge, which is also the source of the high computational demands.

Training is a major bottleneck of neural \ac{PDE} solvers, in accuracy and in computing time. First-order
methods, notably Adam \cite{Kingma2015}, have been reported to often perform poorly, stagnating
at solutions with low accuracy \cite{Krishnapriyan2021,Wang2021,Rathore2024,Wang2022}. This is
attributed not to the expressivity of neural networks but to the ill-conditioning of the
loss landscape \cite{Rathore2024,DeRyck2024,Krishnapriyan2021}. Gauss--Newton and natural
gradient methods, such as energy natural gradient descent \cite{Muller2023}, choose a metric in
function space and pull it back to parameter space through the network \cite{Muller2024,Bioli2026}. Quasi-Newton methods, such as \ac{BFGS} and \ac{SSBroyden} \cite{Urban2025,Kiyani2025},
approximate instead directly the inverse of the Hessian of the loss in parameter space,
without reference to the function space. Both classes reach accuracies far beyond those of Adam \cite{Taylor2022lm,Urban2025,Kiyani2025,Bioli2026}. Adam is limited in accuracy. \ac{BFGS} and
\ac{SSBroyden} store the approximate inverse Hessian as a dense matrix of size $m \times m$, with $m$ the
number of parameters, and update it incrementally at every iteration with rank-two
updates, dot products and matrix-vector products \cite[Section 6.1]{Nocedal2006}, so that their memory and their cost per
iteration grow as $m^{2}$. Gauss--Newton methods require at every iteration the solution of
a linear system of size $m$ with the Gauss--Newton matrix, the Gram matrix of the tangent
vectors of the network. This matrix is symmetric positive semidefinite and severely
ill-conditioned in the orthogonal complement of its kernel. It is dense when the solution is
approximated by a single network on the whole domain, since every parameter acts on the
whole domain. Matrix-free conjugate gradient methods avoid forming it \cite{Jnini2024}, but
the ill-conditioning slows down their convergence, which calls for preconditioning
\cite{Bioli2026}.

In this work we use domain decomposition to address this bottleneck for Gauss--Newton
methods, at two levels. At the level of the approximation, the solution is approximated by
a distributed network, a sum of shallow local networks defined on the subdomains of an
overlapping partition of the domain and weighted by a partition of unity, as in finite
basis \acp{PINN} \cite{Moseley2023}. Each local network
acts only on its subdomain, so that the Gauss--Newton matrix is sparse by blocks, with the
adjacency pattern of the subdomains. At the level of the
solver, the damped Gauss--Newton system is solved by a matrix-free conjugate gradient
method in parameter space with a two-level preconditioner. The main goal is a
preconditioner whose condition number depends neither on the mesh resolution nor on the
number of subdomains, nor on the width or depth of the local networks. The first level is a block
preconditioner on patches of neighbouring local networks. The second level is a deflation
\cite{Nicolaides1987,Tang2009}, that is, a coarse correction in parameter space onto the
preimage of a fixed function space, the span of the partition of unity functions. This preimage is computed independently in each local network, and the
resulting coarse problem is sparse, with one unknown per subdomain. The framework applies to
losses built from weak formulations of the \ac{PDE}, such as Ritz energies and squared dual norms
of the residual. Both sparsity properties require a local metric, as for the Ritz energy.
For nonsymmetric problems the metric of the squared dual norm involves the inverse of the
Riesz map and is not local, and we replace it in the Gauss--Newton matrix by a spectrally
equivalent local one, as in \cite{Bioli2026}. We describe a distributed-memory
implementation in which, to solve the Gauss--Newton system, communication takes place
between neighbouring subdomains and through the coarse problem.

\subsection{Contributions}\label{sec:contributions}
The main contributions of this work are the following.

\begin{enumerate}
\item We formulate the Gauss--Newton method for the squared dual norm of the residual at the
  function space level, for an arbitrary parametrisation map whose differential may have a nontrivial
  kernel.
\item We propose a two-level preconditioner in parameter space for the Gauss--Newton system,
  with a coarse correction onto the preimage of a fixed function space. For the
  distributed network, its first level acts on patches of neighbouring local networks and
  its coarse space is spanned by the partition of unity. For symmetric coercive problems
  with the energy inner product and analytic activation functions, we prove that the
  condition number of the preconditioned Gauss--Newton matrix is bounded independently of
  the number of subdomains and of parameters, up to two constants of the local tangent
  spaces. We also prove that the iterates of the \ac{PCG} method
  have no component in the kernel of the differential of the network.
\item We assess a distributed-memory implementation of the method with \acp{FEINN} on Poisson and
  convection--diffusion--reaction problems in 2D, with up to 3072 subdomains/processes,
  4.9 million finite element degrees of freedom and 125,952 parameters with one hidden
  layer per local network, or 463,872 with two. The number of \ac{PCG} iterations needed to reduce the norm of the
  preconditioned residual by six orders of magnitude stays at about 20, independently of the number of subdomains, the mesh resolution and the depth of the local
  networks, while it grows with the number of subdomains for the one-level preconditioner.
  We observe that the $H^{1}$ error of the trained network, with local networks of up to two
  hidden layers, decays approximately as $h^{2}$, while that of
  the bilinear finite element solution on the same mesh decays as $h$. The method reaches the accuracy
  of \ac{BFGS} and \ac{SSBroyden} 1.7 to 79 times faster.
\end{enumerate}

\subsection{Related work}\label{sec:related}
Bioli et al. \cite{Bioli2026} precondition the conjugate gradient
method with randomised low-rank approximations of the Gauss--Newton matrix, Nyström and
randomised pivoted Cholesky, which exploit the fast decay of its spectrum for a single
global network (provided it is deep enough). Kronecker-factored approximate curvature \cite{Dangel2024} approximates it by a
block-diagonal matrix, with one Kronecker-factored block per layer. Our preconditioner
exploits instead the locality of the distributed network. Its blocks are associated with
patches of subdomains rather than with layers, and its coarse correction keeps its
condition number bounded as the number of subdomains grows.

Domain decomposition has entered neural \ac{PDE} solvers through the architecture and through
the training. Extended \acp{PINN} \cite{Jagtap2020xpinn} use one network per subdomain, coupled by
interface terms in the loss, and have been parallelised by distributing the networks over
processes \cite{Shukla2021}. Finite basis \acp{PINN} \cite{Moseley2023} need no interface terms, thanks to
the partition of unity. Their multilevel extension \cite{Dolean2024} adds networks on coarser
partitions, which propagate information across the domain. Our distributed network has a
single level, and global communication comes instead from the solver, through the coarse
correction of the Gauss--Newton system. Partition of unity networks learn the partition of unity and combine it with local
polynomials \cite{Lee2021,Trask2022}, and have been combined with \acp{PINN} for inverse problems
\cite{Rodriguez2024}. In variational \acp{PINN}, the test space has been decomposed into subdomains
\cite{Kharazmi2021,Taylor2024}. In deep domain decomposition methods, a network per subdomain
is trained within a Schwarz iteration, with interface data from its neighbours
\cite{Li2020deepddm,Li2020d3m,Snyder2023}. Finite basis \acp{PINN} have also been trained by
additive, multiplicative and hybrid Schwarz methods, with a preliminary coarse correction
by a small global network \cite{Dolean2022}. In parameter space, L-BFGS has been preconditioned
by nonlinear Schwarz methods, on a decomposition of the parameters by layers
\cite{Kopanicakova2024} or by subdomains \cite{SalvadoBenasco2026}. Gauss--Newton methods have been
applied to finite basis \acp{PINN}, whose Gauss--Newton matrix is sparse by blocks
\cite{Heinlein2025,Korolev2026}, with a sparse direct solver or a conjugate gradient method
preconditioned by one-level additive Schwarz on patches of subdomains \cite{Korolev2026}.
One-level Schwarz preconditioners have also been used for randomised neural networks,
whose training is a linear least-squares problem \cite{Shang2025}. These works minimise
collocation losses. To our knowledge, none of their preconditioners in parameter space has
a coarse correction, and domain decomposition has not been combined with \acp{FEINN}.

Our preconditioner borrows from two-level overlapping Schwarz methods \cite{Toselli2005}. Its
coarse space, spanned by the partition of unity, is of Nicolaides type \cite{Nicolaides1987,Sarkis2003}. The coarse correction is combined with the first level as in the balancing
preconditioner \cite{Mandel1993}, in the A-DEF2 form of \cite{Tang2009}. The parametrisation by a
network brings two differences with the linear setting. First, the preimage of the coarse
space depends on the parameters, through the differential of the network and its kernel,
and is recomputed at every Gauss--Newton iteration. Second, the bound on the condition
number depends, as in the linear theory, on the overlap of the subdomains, but also on two
constants of the local tangent spaces.

\subsection{Outline}\label{sec:outline}
Section~\ref{sec:gn} formulates the minimisation of the dual norm of the residual, introduces
the parametrisation map and derives the Gauss--Newton method. Section~\ref{sec:deflation} builds the
two-level preconditioner for an arbitrary parametrisation map, from a coarse space and its
preimage, and gives conditions under which the conjugate gradient iterates have no
component in the kernel of the differential. Section~\ref{sec:distributed} applies it to the
distributed network and proves the bound on the condition number. Section~\ref{sec:algo} realises the
method with \acp{FEINN} in a distributed-memory setting,
Section~\ref{sec:experiments} assesses it on Poisson and convection--diffusion--reaction problems, and
Section~\ref{sec:conclusions} draws conclusions. Appendix~\ref{app:regularity} proves the
regularity of the parametrisation map.

%% file: sections/01_gauss_newton.tex
\section{Gauss--Newton methods for the neural approximation of PDEs}\label{sec:gn}
This section sets the residual minimisation problem for the approximation of \acp{PDE} with
the dual norm of the residual as loss, introduces the parametrisation map from the
parameter space to the solution space, and derives the Gauss--Newton method for this
loss. 

\subsection{Setting}\label{sec:setting}
Let $U$ be a real Hilbert space with inner product $(\cdot, \cdot)_{U}$ and norm
$\lVert \cdot \rVert_{U}$, let $U'$ be its dual and $\langle \cdot, \cdot \rangle$ the duality pairing. The
Riesz map $M : U \to U'$, $\langle M v, w \rangle = (v, w)_{U}$ for all $v , w \in U$, is an
isometric isomorphism, and
\begin{equation}\label{eq:riesz-norm}
\lVert \ell \rVert_{U'} = \sup_{v \in U , v \ne 0} \frac{\langle \ell, v \rangle}{\lVert v \rVert_{U}} = \lVert M^{- 1} \ell \rVert_{U} , \quad \ell \in U' .
\end{equation}

The problem is to find $u^{*} \in U$ such that
\begin{equation}\label{eq:weak}
a (u^{*} , v) = \ell (v) \quad \forall v \in U ,
\end{equation}
where $a : U \times U \to \mathbb{R}$ is bilinear and $\ell \in U'$. We assume that $a$ is
continuous and inf-sup stable,
\begin{equation}\label{eq:infsup}
\lvert a (v , w) \rvert \le \gamma \lVert v \rVert_{U} \lVert w \rVert_{U} , \quad \inf_{v \in U} \sup_{w \in U} \frac{a (v , w)}{\lVert v \rVert_{U} \lVert w \rVert_{U}} \ge \beta_{0} > 0 ,
\end{equation}
with the analogous condition on the adjoint, so that \eqref{eq:weak} is well posed. Equivalently,
the operator $A : U \to U'$ defined by $\langle A v, w \rangle = a (v , w)$ is an isomorphism with
$\lVert A \rVert \le \gamma$ and $\lVert A^{- 1} \rVert \le \beta_{0}^{- 1}$. Inhomogeneous essential boundary
conditions are handled by a lifting absorbed into $\ell$. The framework
covers coercive, indefinite and nonsymmetric problems. The residual of $w \in U$ is the functional
\begin{equation}\label{eq:residual}
\mathcal{R} (w) := \ell - a (w , \cdot) = A (u^{*} - w) \in U' .
\end{equation}

\begin{proposition}\label{prop:equiv}
For every $w \in U$,
  \begin{equation}\label{eq:equiv}
\beta_{0} \lVert w - u^{*} \rVert_{U} \le \lVert \mathcal{R} (w) \rVert_{U'} \le \gamma \lVert w - u^{*} \rVert_{U} .
\end{equation}
\end{proposition}

\begin{proof}
By \eqref{eq:residual}, $\mathcal{R} (w) = A (u^{*} - w)$, and the bounds on $\lVert A \rVert$ and $\lVert A^{- 1} \rVert$ give
  the two inequalities.
\end{proof}

The dual norm of the residual is thus equivalent to the error, with constants that
depend only on the problem. By \eqref{eq:riesz-norm},
$\lVert \mathcal{R} (w) \rVert_{U'}^{2} = \langle \mathcal{R} (w), M^{- 1} \mathcal{R} (w) \rangle$.

\subsection{The dual norm of the residual as a loss}\label{sec:dualnorm}
We consider as the loss on $U$ the squared dual norm of the residual,
\begin{equation}\label{eq:f}
f (w) := \frac{1}{2} \lVert \mathcal{R} (w) \rVert_{U'}^{2} = \frac{1}{2} \langle A (w - u^{*}), M^{- 1} A (w - u^{*}) \rangle .
\end{equation}
With the symmetric bilinear form
\begin{equation}\label{eq:g}
g (v , w) := \langle A v, M^{- 1} A w \rangle = (M^{- 1} A v, M^{- 1} A w)_{U} , \quad v , w \in U ,
\end{equation}
$f (w) = \frac{1}{2} g (w - u^{*} , w - u^{*})$, and by Proposition~\ref{prop:equiv}
\begin{equation}\label{eq:g-equiv}
\beta_{0}^{2} \lVert v \rVert_{U}^{2} \le g (v , v) \le \gamma^{2} \lVert v \rVert_{U}^{2} \quad \forall v \in U .
\end{equation}
So $g$ is an inner product on $U$, the pullback of $(\cdot, \cdot)_{U}$ through
$M^{- 1} A$, equivalent to $(\cdot, \cdot)_{U}$, and $f$ is half the square of the
$g$-distance to $u^{*}$. We write $\lVert v \rVert_{g}^{2} := g (v , v)$.

If $a$ is symmetric and coercive and $(v, w)_{U} := a (v , w)$, then $M = A$, $g = a$
and
\begin{equation}\label{eq:ritz}
f (w) = \frac{1}{2} \lVert w - u^{*} \rVert_{a}^{2} = \underbrace{\frac{1}{2} a (w , w) - \ell (w)}_{E (w)} + \frac{1}{2} a (u^{*} , u^{*}) ,
\end{equation}
with $E$ the Ritz energy, so $f$ and $E$ differ by a constant and have the same
minimisers.

\subsection{The parametrisation map}\label{sec:param}
Let $\mathcal{P} = \mathbb{R}^{m}$ be the parameter space, a flat manifold with tangent space
$T_{\theta} \mathcal{P} \cong \mathbb{R}^{m}$ at any $\theta \in \mathcal{P}$. Elements of $T_{\theta} \mathcal{P}$ are called directions.
A \emph{parametrisation map} is a $C^{1}$ map\footnote{Differentiability is with respect to the parameters $\theta$, for $\varphi$ as a map into $U$, and is not the smoothness of the network as a function of $x$. For a fully connected network on a bounded domain composed with a bounded linear map into $U \subset H^{1} (\Omega)$, an activation function in $C^{k + 1} (\mathbb{R})$ gives a $C^{k}$ parametrisation map, the extra order being the derivative in $x$ required by $H^{1}$. The proof is elementary and is given in Appendix~\ref{app:regularity}. Activation functions in $C^{2}$ are therefore assumed throughout and in $C^{3}$ where second derivatives of $\varphi$ are used. The rectified linear unit gives a map that is continuous into $H^{1} (\Omega)$ but not differentiable with respect to parameters.}
\begin{equation*}
\varphi : \mathcal{P} \to U ,
\end{equation*}
whose image $\varphi (\mathcal{P}) \subset U$ is the set of approximants. In our applications
$\varphi (\theta)$ is a neural network with parameters $\theta$ composed
with the operations that produce an element of $U$.
The differential of $\varphi$ at $\theta$ is the
linear map
\begin{equation}\label{eq:dphi}
\mathrm{d}\varphi_{\theta} : T_{\theta} \mathcal{P} \to U , \quad \mathrm{d}\varphi_{\theta} \xi = \sum_{k = 1}^{m} \xi_{k} \, \partial_{\theta_{k}} \varphi (\theta) ,
\end{equation}
and its image
\begin{equation}\label{eq:Ttheta}
T_{\theta} := \mathrm{d}\varphi_{\theta} (T_{\theta} \mathcal{P}) = \operatorname{span} \{\partial_{\theta_{k}} \varphi (\theta) : k = 1 , \dots , m\} \subset U
\end{equation}
is the \emph{generalised tangent space} at $\varphi (\theta)$, generalised because $\mathrm{d}\varphi_{\theta}$
need not be injective, in which case $\varphi (\mathcal{P})$ need not be a manifold near
$\varphi (\theta)$ and has no tangent space there in the usual sense. The kernel
\begin{equation}\label{eq:K}
K_{\theta} := \ker(\mathrm{d}\varphi_{\theta}) \subset T_{\theta} \mathcal{P}
\end{equation}
is nontrivial for neural networks in general and depends on $\theta$.

The space $T_{\theta} \mathcal{P}$ has no canonical inner product. We use the Euclidean one,
$\xi \cdot \eta$ with norm $\lvert \xi \rvert$, only to fix the complement
$X_{\theta} := \{\xi \in T_{\theta} \mathcal{P} : \xi \cdot \kappa = 0 \text{ for all } \kappa \in K_{\theta}\}$ of
$K_{\theta}$ and to damp the Gauss--Newton system. Any other inner product could be used, with the
complement and the damping defined by it.

The loss on parameter space is $\mathcal{L} := f \circ \varphi : \mathcal{P} \to \mathbb{R}$. Using \eqref{eq:f} and
\eqref{eq:g},
\begin{equation}\label{eq:L}
\mathcal{L} (\theta) = \frac{1}{2} \lVert \mathcal{R} (\varphi (\theta)) \rVert_{U'}^{2} = \frac{1}{2} \lVert e (\theta) \rVert_{g}^{2} , \quad e (\theta) := \varphi (\theta) - u^{*} .
\end{equation}

\subsection{Newton and Gauss--Newton}\label{sec:newton}
The first derivative of $\mathcal{L}$ at $\theta$ is the covector $\mathrm{d} \mathcal{L}_{\theta} \in T_{\theta} \mathcal{P}^{*}$,
\begin{equation}\label{eq:dL}
\mathrm{d} \mathcal{L}_{\theta} [\xi] = g (\mathrm{d}\varphi_{\theta} \xi , e (\theta)) = - \langle A \, \mathrm{d}\varphi_{\theta} \xi, M^{- 1} \mathcal{R} (\varphi (\theta)) \rangle .
\end{equation}
Both $\mathrm{d}\varphi_{\theta} \xi$ and $e (\theta)$ depend on $\theta$. If $\varphi$ is $C^{2}$, the second derivative is
\begin{equation}\label{eq:d2L}
\mathrm{d}^{2} \mathcal{L}_{\theta} [\xi , \eta] = \underbrace{g (\mathrm{d}\varphi_{\theta} \xi , \mathrm{d}\varphi_{\theta} \eta)}_{\text{Gauss-Newton}} + \underbrace{g (\mathrm{d}^{2} \varphi_{\theta} [\xi , \eta] , e (\theta))}_{\text{curvature of} \varphi} ,
\end{equation}
where $\mathrm{d}^{2} \varphi_{\theta} : T_{\theta} \mathcal{P} \times T_{\theta} \mathcal{P} \to U$ is the Hessian of $\varphi$ for the
flat connection of $\mathbb{R}^{m}$, that is, the bilinear map of second partial derivatives.\footnote{The second derivative of a map between manifolds requires a connection $\nabla$ on $T \mathcal{P}$ to compare $\mathrm{d}\varphi_{\theta} \xi$ with $\mathrm{d} \varphi_{\theta'} \xi'$ at nearby points. The covariant Hessian is $(\nabla \mathrm{d} \varphi)_{\theta} [\xi , \eta] := \partial_{\eta} (\mathrm{d} \varphi [\tilde{\xi}]) - \mathrm{d} \varphi_{\theta} [\nabla_{\eta} \tilde{\xi}]$ for any extension $\tilde{\xi}$ of $\xi$, in coordinates $\sum_{k , l} \xi_{k} \eta_{l} (\partial^{2}_{\theta_{k} \theta_{l}} \varphi (\theta) - \sum_{j} \Gamma^{j}_{k l} \partial_{\theta_{j}} \varphi (\theta))$. Two connections differ by a tensor $\Delta (\xi , \eta) \in T_{\theta} \mathcal{P}$ and their Hessians by $\mathrm{d}\varphi_{\theta} \Delta (\xi , \eta) \in T_{\theta}$. On $\mathcal{P} = \mathbb{R}^{m}$ the flat connection, $\Gamma = 0$, gives the symmetric bilinear map of second partial derivatives. Under a change of connection the first term of \eqref{eq:d2L} is unchanged and the second changes by $\mathrm{d} \mathcal{L}_{\theta} [\Delta (\xi , \eta)]$, which vanishes only at the critical points of $\mathcal{L}$. The Gauss--Newton form is the connection-independent part of the Hessian of $\mathcal{L}$, and the Newton method on $\mathcal{P}$ depends on the connection while the Gauss--Newton method does not.}
The first term is positive semidefinite. The second vanishes at a solution, is not signed in
general, and makes the Newton Hessian expensive and indefinite. The Gauss--Newton method approximates the Hessian by dropping the second term.

\begin{definition}\label{def:H}
The Gauss--Newton form at $\theta$ is the pullback of $g$ through $\varphi$,
  \begin{equation}\label{eq:H}
H_{\theta} := \varphi^{*} g , \quad H_{\theta} (\xi , \eta) = g (\mathrm{d}\varphi_{\theta} \xi , \mathrm{d}\varphi_{\theta} \eta) ,
\end{equation}
  a symmetric positive semidefinite bilinear form on $T_{\theta} \mathcal{P}$. In the basis of $\mathbb{R}^{m}$
  it is the Gram matrix of the tangent vectors in the $g$ inner product,
  $(H_{\theta})_{k l} = g (\partial_{\theta_{k}} \varphi , \partial_{\theta_{l}} \varphi)$.
\end{definition}

The Gauss--Newton step $\zeta \in T_{\theta} \mathcal{P}$ is a solution of
\begin{equation}\label{eq:gn-system}
H_{\theta} (\zeta , \xi) = - \mathrm{d} \mathcal{L}_{\theta} [\xi] \quad \forall \xi \in T_{\theta} \mathcal{P} .
\end{equation}
Equivalently, $\zeta$ is a stationary point of the quadratic model
\begin{equation}\label{eq:model}
q_{\theta} (\zeta) := \mathcal{L} (\theta) + \mathrm{d} \mathcal{L}_{\theta} [\zeta] + \frac{1}{2} H_{\theta} (\zeta , \zeta) , \quad \zeta \in T_{\theta} \mathcal{P} ,
\end{equation}
the second-order Taylor expansion of $\mathcal{L}$ at $\theta$ with $\mathrm{d}^{2} \mathcal{L}_{\theta}$ replaced by
the first term of \eqref{eq:d2L}.

\begin{proposition}\label{prop:gn}
Let $\theta \in \mathcal{P}$ and let $P_{\theta}$ be the $g$-orthogonal projection of $U$ onto
  $T_{\theta}$.
\begin{enumerate}[label=(\roman*)]
\item $\ker(H_{\theta}) = K_{\theta}$ and $\mathrm{d} \mathcal{L}_{\theta}$ vanishes on $K_{\theta}$. Hence
    \eqref{eq:gn-system} has a solution, and its solution set is $\zeta^{*} + K_{\theta}$ for a unique
    $\zeta^{*} \in X_{\theta}$.
\item Every solution $\zeta$ of \eqref{eq:gn-system} satisfies
    \begin{equation}\label{eq:projection}
\mathrm{d}\varphi_{\theta} \zeta = - P_{\theta} \, e (\theta) .
\end{equation}
\end{enumerate}
\end{proposition}

\begin{proof}
(i) $H_{\theta} (\xi , \xi) = \lVert \mathrm{d}\varphi_{\theta} \xi \rVert_{g}^{2}$ vanishes if and only if
  $\mathrm{d}\varphi_{\theta} \xi = 0$, so $\ker(H_{\theta}) = K_{\theta}$. By \eqref{eq:dL}, $\mathrm{d} \mathcal{L}_{\theta}$ vanishes on
  $K_{\theta}$. The form $H_{\theta}$ is nondegenerate on $X_{\theta}$, so there is a unique
  $\zeta^{*} \in X_{\theta}$ with $H_{\theta} (\zeta^{*} , \xi) = - \mathrm{d} \mathcal{L}_{\theta} [\xi]$ for all $\xi \in X_{\theta}$.
  For $\xi \in K_{\theta}$ both sides of this equation vanish, so it holds for all
  $\xi \in T_{\theta} \mathcal{P}$ and $\zeta^{*}$ solves \eqref{eq:gn-system}. Two solutions differ by an element of
  $\ker(H_{\theta}) = K_{\theta}$.
  (ii) By \eqref{eq:gn-system} and \eqref{eq:dL}, $g (\mathrm{d}\varphi_{\theta} \zeta + e (\theta) , \mathrm{d}\varphi_{\theta} \xi) = 0$ for all
  $\xi$, that is $\mathrm{d}\varphi_{\theta} \zeta + e (\theta) \perp_{g} T_{\theta}$. Since $\mathrm{d}\varphi_{\theta} \zeta \in T_{\theta}$, this
  characterises $\mathrm{d}\varphi_{\theta} \zeta$ as $- P_{\theta} e (\theta)$.
\end{proof}

Since $\varphi (\theta + \zeta) = \varphi (\theta) + \mathrm{d}\varphi_{\theta} \zeta + O (\lvert \zeta \rvert^{2})$, a
Gauss--Newton step moves $\varphi (\theta)$ by the $g$-orthogonal projection of $- e (\theta)$ onto
$T_{\theta}$ up to second order, in the symmetric coercive case the Galerkin projection of the
error in the energy inner product. The part of the error outside $T_{\theta}$ does not enter
the step.

The form $H_{\theta}$ is singular on $K_{\theta}$ and may be ill-conditioned on $X_{\theta}$,
see \eqref{eq:frame}. Following \cite{Levenberg1944} and \cite{Marquardt1963} we solve instead
\begin{equation}\label{eq:lm}
H_{\theta} (\zeta_{\lambda} , \xi) + \lambda \, \zeta_{\lambda} \cdot \xi = - \mathrm{d} \mathcal{L}_{\theta} [\xi] \quad \forall \xi \in T_{\theta} \mathcal{P} , \quad \lambda > 0 .
\end{equation}
The damped form
\begin{equation}\label{eq:Hlam}
H_{\theta}^{\lambda} (\xi , \eta) := H_{\theta} (\xi , \eta) + \lambda \, \xi \cdot \eta
\end{equation}
is positive definite, so \eqref{eq:lm} has a unique solution $\zeta_{\lambda}$, the minimiser of the
strictly convex model \eqref{eq:model} with $H_{\theta}^{\lambda}$ in place of $H_{\theta}$. As
$\lambda \to \infty$, $\zeta_{\lambda} = - \lambda^{- 1} \nabla \mathcal{L} (\theta) + O (\lambda^{- 2})$, with
$\nabla \mathcal{L} (\theta)$ the Euclidean representative of $\mathrm{d} \mathcal{L}_{\theta}$, so $\lambda$ plays the
role of a trust region radius, with the steepest descent direction as limit. Its adaptation
is described in Section~\ref{sec:experiments}.

The step $\zeta_{\lambda}$ lies in $X_{\theta}$. For $\xi \in K_{\theta}$, \eqref{eq:lm} reduces to
$\lambda \, \zeta_{\lambda} \cdot \xi = 0$, since $\mathrm{d}\varphi_{\theta} \xi = 0$ and $\mathrm{d} \mathcal{L}_{\theta} [\xi] = 0$
by Proposition~\ref{prop:gn}. On $X_{\theta}$, \eqref{eq:lm} is the damped restriction of \eqref{eq:gn-system} to $X_{\theta}$,
where $H_{\theta}$ is positive definite, so $\zeta_{\lambda} \to \zeta^{*}$ as $\lambda \to 0$.

The form $H_{\theta}$ is the Gram matrix of the tangent vectors $\partial_{\theta_{k}} \varphi (\theta)$
in the inner product $g$, and its condition number on $X_{\theta}$,
\begin{equation}\label{eq:frame}
\kappa (H_{\theta}) = \frac{\max_{\xi \in X_{\theta} , \lvert \xi \rvert = 1} \lVert \mathrm{d}\varphi_{\theta} \xi \rVert_{g}^{2}}{\min_{\xi \in X_{\theta} , \lvert \xi \rvert = 1} \lVert \mathrm{d}\varphi_{\theta} \xi \rVert_{g}^{2}} ,
\end{equation}
is the frame ratio of the tangent vectors, a property of the parametrisation map that no
choice of loss changes, while the metric $g$ is equivalent to the inner product of $U$ by
\eqref{eq:g-equiv} with constants independent of any discretisation.

\begin{remark}[the dual norm itself is not a suitable loss]
Consider $\tilde{f} (w) := \lVert \mathcal{R} (w) \rVert_{U'} = \lVert w - u^{*} \rVert_{g}$ instead of its
  square. Its Hessian at $w \ne u^{*}$ is
  \begin{equation}\label{eq:cone}
\frac{1}{\lVert e \rVert_{g}} (g (\cdot , \cdot) - \frac{g (\cdot , e) \, g (e , \cdot)}{\lVert e \rVert_{g}^{2}}) , \quad e = w - u^{*} ,
\end{equation}
  positive semidefinite and zero on the radial direction $e$. The Gauss--Newton form of
  $\tilde{\mathcal{L}} = \tilde{f} \circ \varphi$ is
  $\tilde{H}_{\theta} = \tilde{\mathcal{L}} (\theta)^{- 1} (H_{\theta} - \mathrm{d} \tilde{\mathcal{L}}_{\theta} \otimes \mathrm{d} \tilde{\mathcal{L}}_{\theta})$.
  If $e (\theta) \in T_{\theta}$, then $\tilde{H}_{\theta}$ is singular on the $\xi$ with
  $\mathrm{d}\varphi_{\theta} \xi = e (\theta)$, where $\mathrm{d} \tilde{\mathcal{L}}_{\theta} [\xi] = \lVert e (\theta) \rVert_{g} \ne 0$,
  so the Gauss--Newton system is inconsistent unless damped. Otherwise its solution is
  $\zeta^{*} \lVert e (\theta) \rVert_{g}^{2} / \lVert (I - P_{\theta}) e (\theta) \rVert_{g}^{2}$, the step of
  Proposition~\ref{prop:gn} scaled by a factor unbounded as $e (\theta)$ approaches $T_{\theta}$. Squaring the
  norm removes the scaling and the rank-one term, and the system is consistent at every
  $\theta$ with a bounded solution, Proposition~\ref{prop:gn}. We optimise the squared dual norm in
  Section~\ref{sec:experiments}.
\end{remark}

\begin{remark}[natural gradient descent]
The Gauss--Newton form \eqref{eq:H} is the Gram matrix of the tangent vectors in the metric
  $g$, so the damped step \eqref{eq:lm} is the regularised natural gradient direction of
  \cite{Amari1998} for the metric $g$ on $U$, in the sense of \cite{Muller2024}, where the
  correspondence between natural gradient and Gauss--Newton methods is discussed. For a
  symmetric coercive problem with the energy inner product, $g = a$ and the method is the
  energy natural gradient descent of \cite{Muller2023}, for which matrix-free and randomised
  preconditioned solvers are studied in \cite{Bioli2026}.
\end{remark}

\begin{remark}[an equivalent metric in the Gauss--Newton form]\label{rem:metric}
Let $\tilde{g}$ be an inner product on $U$ equivalent to $g$,
  $c_{1} \tilde{g} (v , v) \le g (v , v) \le c_{2} \tilde{g} (v , v)$ for all $v \in U$, and let
  $\tilde{H}_{\theta} := \varphi^{*} \tilde{g}$ be its pullback, with the damped form
  $\tilde{H}_{\theta}^{\lambda}$ as in \eqref{eq:Hlam}. The method that solves
  $\tilde{H}_{\theta}^{\lambda} \zeta = - \mathrm{d} \mathcal{L}_{\theta}$ in place of \eqref{eq:lm} has the following
  properties. The step is a descent direction, $\mathrm{d} \mathcal{L}_{\theta} [\zeta] = - \tilde{H}_{\theta}^{\lambda} (\zeta , \zeta) < 0$
  unless $\mathrm{d} \mathcal{L}_{\theta} = 0$, so the line search of Section~\ref{sec:dn-algorithm} applies. Its image is
  $\mathrm{d}\varphi_{\theta} \zeta = - \tilde{P}_{\theta} S e (\theta)$ for $\lambda = 0$, with $S : U \to U$
  defined by $\tilde{g} (S v , w) = g (v , w)$ and $\tilde{P}_{\theta}$ the $\tilde{g}$-orthogonal
  projection onto $T_{\theta}$, so that \eqref{eq:projection} holds with $g$ replaced by $\tilde{g}$
  and the error by $S e (\theta)$, and $S = I$ when $\tilde{g} = g$. The model \eqref{eq:model} with
  $\tilde{H}_{\theta}$ is a quadratic model of $\mathcal{L}$ whose Hessian is within the factors
  $c_{1}$ and $c_{2}$ of the Gauss--Newton form, so the step is the Gauss--Newton step up to
  the equivalence constants, and it is the natural gradient direction for the metric
  $\tilde{g}$. Everything in Section~\ref{sec:deflation} and Section~\ref{sec:distributed} uses of $g$ only that it
  is an inner product on $U$ equivalent to $(\cdot, \cdot)_{U}$, and Section~\ref{sec:dn-stable} that
  $g = a$ is symmetric, coercive and local, so all of it holds for $\tilde{H}_{\theta}$ when
  $\tilde{g}$ has these properties, whereas for a nonsymmetric $a$ the form $g$ of \eqref{eq:g}
  itself is not local, see Section~\ref{sec:dn-coarse}. This is the setting of the
  convection--diffusion--reaction experiments of Section~\ref{sec:exp-cdr}, where $\tilde{g}$ is the
  diffusion part of $a$.
\end{remark}

%% file: sections/02_deflation.tex
\section{A two-level preconditioner for the Gauss--Newton system}\label{sec:deflation}
We precondition the damped Gauss--Newton system \eqref{eq:lm} with a two-level preconditioner
whose levels, patches of parameters and a coarse space, live in $T_{\theta} \mathcal{P}$ at a fixed
$\theta$. The outer iteration is unchanged. Throughout this section $\theta \in \mathcal{P}$ is fixed, $\lambda > 0$ except where $\lambda = 0$
is stated, and $H_{\theta}^{\lambda}$ is the damped Gauss--Newton form \eqref{eq:Hlam}. We identify bilinear forms on $T_{\theta} \mathcal{P}$ with the linear maps
$T_{\theta} \mathcal{P} \to T_{\theta} \mathcal{P}^{*}$ they induce, $H_{\theta}^{\lambda} \xi := H_{\theta}^{\lambda} (\xi , \cdot)$,
so that $\langle H_{\theta}^{\lambda} \xi, \eta \rangle = H_{\theta}^{\lambda} (\xi , \eta)$ with $\langle \cdot, \cdot \rangle$ the
pairing of $T_{\theta} \mathcal{P}^{*}$ and $T_{\theta} \mathcal{P}$, and the damped system \eqref{eq:lm} reads
$H_{\theta}^{\lambda} \zeta_{\lambda} = - \mathrm{d} \mathcal{L}_{\theta}$. A \emph{preconditioner} is a symmetric
positive definite linear map $B : T_{\theta} \mathcal{P}^{*} \to T_{\theta} \mathcal{P}$, that is, $\omega [B \sigma] = \sigma [B \omega]$
and $\omega [B \omega] > 0$ for covectors $\omega , \sigma \ne 0$. The preconditioned operator
$B H_{\theta}^{\lambda} : T_{\theta} \mathcal{P} \to T_{\theta} \mathcal{P}$ is self-adjoint and positive definite for the
inner product $\langle H_{\theta}^{\lambda} \cdot, \cdot \rangle$, and its condition number
$\kappa (B H_{\theta}^{\lambda})$ governs the convergence of the conjugate gradient method for
\eqref{eq:lm} with preconditioner $B$.

\subsection{The coarse space and its preimage}\label{sec:coarse}
The convergence of the conjugate gradient method with preconditioner $B$ is limited by
the smallest eigenvalues of $B H_{\theta}^{\lambda}$. The two-level method adds to $B$ a correction
on a subspace of $T_{\theta} \mathcal{P}$, after which the eigenvalue on that subspace is one and the
remaining spectrum is that of the projected operator on the $H_{\theta}^{\lambda}$-orthogonal
complement, see Proposition~\ref{prop:Bmul}. The subspace is the preimage of a fixed subspace of $U$.

\begin{definition}\label{def:coarse}
Let $V_{0} \subset U$ be a subspace of dimension $N$ with basis $w_{1} , \dots , w_{N}$, and let
  $W : \mathbb{R}^{N} \to U$, $W \alpha := \sum_{i} \alpha_{i} w_{i}$. We call $V_{0}$ the \emph{coarse space}. We assume
  \begin{equation}\label{eq:V0assump}
V_{0} \subset T_{\theta} ,
\end{equation}
  and call a linear map $Z_{\theta} : \mathbb{R}^{N} \to T_{\theta} \mathcal{P}$ with
  \begin{equation}\label{eq:preimage}
\mathrm{d}\varphi_{\theta} Z_{\theta} = W
\end{equation}
  a \emph{preimage} of $V_{0}$ at $\theta$.
\end{definition}

By \eqref{eq:V0assump} a preimage exists, and it is unique up to linear maps into $K_{\theta}$.
Exactly one has its range in $X_{\theta}$, the \emph{$K_{\theta}$-orthogonal preimage}
\begin{equation}\label{eq:pinv}
Z_{\theta} = \mathrm{d}\varphi_{\theta}^{+} W ,
\end{equation}
with $\mathrm{d}\varphi_{\theta}^{+} : U \to T_{\theta} \mathcal{P}$ the Moore--Penrose pseudo-inverse of $\mathrm{d}\varphi_{\theta}$
for the Euclidean inner product on $T_{\theta} \mathcal{P}$ and the inner product of $U$, so that each
column $\mathrm{d}\varphi_{\theta}^{+} w_{i}$ is the solution of $\mathrm{d}\varphi_{\theta} \tau = w_{i}$ of minimum Euclidean
norm. This is how it is computed, see Section~\ref{sec:algo}.

\subsection{Deflation by the coarse correction}\label{sec:correction}
Given a preimage $Z_{\theta}$, the damped Gauss--Newton method restricted to the affine
subspace
\begin{equation}\label{eq:affine}
\theta + \operatorname{range}(Z_{\theta}) = \{\theta + Z_{\theta} \alpha : \alpha \in \mathbb{R}^{N}\}
\end{equation}
is
\begin{equation}\label{eq:coarse-system}
\alpha \in \mathbb{R}^{N} : \quad H_{\theta}^{\lambda} (Z_{\theta} \alpha , Z_{\theta} \alpha') = - \mathrm{d} \mathcal{L}_{\theta} [Z_{\theta} \alpha'] \quad \forall \alpha' \in \mathbb{R}^{N} .
\end{equation}

\begin{proposition}\label{prop:galerkin}
The system \eqref{eq:coarse-system} is
  \begin{equation}\label{eq:galerkin}
g (W \alpha , W \alpha') + \lambda \, Z_{\theta} \alpha \cdot Z_{\theta} \alpha' = - g (e (\theta) , W \alpha') \quad \forall \alpha' \in \mathbb{R}^{N} ,
\end{equation}
  and it has a unique solution for every $\lambda \ge 0$ and every preimage $Z_{\theta}$
  such that $\mathrm{d}\varphi_{\theta} Z_{\theta} = W$.
  For $\lambda = 0$ it is the Galerkin problem on $V_{0}$ for the error,
  \begin{equation}\label{eq:galerkin0}
v_{0} = W \alpha \in V_{0} : \quad g (v_{0} , w) = - g (e (\theta) , w) \quad \forall w \in V_{0} ,
\end{equation}
  whose solution is $v_{0} = - P_{0} e (\theta)$, with $P_{0}$ the $g$-orthogonal projection onto
  $V_{0}$. The bilinear form $g (W \alpha , W \alpha')$ does not depend on $\theta$.
\end{proposition}

\begin{proof}
By \eqref{eq:H}, \eqref{eq:dL} and \eqref{eq:preimage}, $H_{\theta} (Z \alpha , Z \alpha') = g (\mathrm{d}\varphi_{\theta} Z \alpha , \mathrm{d}\varphi_{\theta} Z \alpha') = g (W \alpha , W \alpha')$
  and $\mathrm{d} \mathcal{L}_{\theta} [Z \alpha'] = g (\mathrm{d}\varphi_{\theta} Z \alpha' , e (\theta)) = g (W \alpha' , e (\theta))$. The form
  $g (W \alpha , W \alpha)$ is positive definite on $\mathbb{R}^{N}$ because $W$ is injective and $g$ is an
  inner product, and the damping term is positive definite since $Z_{\theta}$ is injective, as
  $W = \mathrm{d}\varphi_{\theta} Z_{\theta}$ is, so the left-hand side of \eqref{eq:galerkin}
  is positive definite for every $\lambda \ge 0$. For $\lambda = 0$, \eqref{eq:galerkin0} characterises
  $v_{0} + e (\theta) \perp_{g} V_{0}$ with $v_{0} \in V_{0}$.
\end{proof}

The \emph{coarse step} is $\zeta_{0} := Z_{\theta} \alpha$, with $\mathrm{d}\varphi_{\theta} \zeta_{0} = W \alpha$. Only
the damping term $\lambda \, Z_{\theta}^{T} Z_{\theta}$ of \eqref{eq:galerkin}, diagonal in
Section~\ref{sec:distributed}, changes with $\theta$. If $\varphi$ is affine along $\operatorname{range}(Z_{\theta})$,
$\varphi (\theta + Z_{\theta} \alpha) = \varphi (\theta) + W \alpha$, then $\mathcal{L} (\theta + Z_{\theta} \alpha)$ is
quadratic in $\alpha$ with Hessian $g (W \alpha , W \alpha')$, and $\zeta_{0}$ with $\lambda = 0$ is
the exact minimiser of $\mathcal{L}$ over \eqref{eq:affine}, as when the coarse directions act on the
output layer of a network.

\subsection{The balancing preconditioner}\label{sec:multiplicative}
Let $q_{\theta}^{\lambda}$ be the quadratic model \eqref{eq:model} with the damped form
$H_{\theta}^{\lambda}$ in place of $H_{\theta}$,
\begin{equation}\label{eq:model-damped}
q_{\theta}^{\lambda} (\zeta) := \mathcal{L} (\theta) + \mathrm{d} \mathcal{L}_{\theta} [\zeta] + \frac{1}{2} H_{\theta}^{\lambda} (\zeta , \zeta) , \quad \zeta \in T_{\theta} \mathcal{P} ,
\end{equation}
so that \eqref{eq:lm} is its stationarity condition and the coarse step $\zeta_{0} := Z_{\theta} \alpha$
of Proposition~\ref{prop:galerkin} is its minimiser over $\operatorname{range}(Z_{\theta})$. Let
\begin{equation}\label{eq:Q}
E := Z_{\theta}^{T} H_{\theta}^{\lambda} Z_{\theta} , \quad Q := Z_{\theta} E^{- 1} Z_{\theta}^{T} : T_{\theta} \mathcal{P}^{*} \to T_{\theta} \mathcal{P} ,
\end{equation}
where $Z_{\theta}^{T} : T_{\theta} \mathcal{P}^{*} \to \mathbb{R}^{N}$ is the transpose, $(Z_{\theta}^{T} \omega)_{i} = \omega [Z_{\theta} e_{i}]$
with $e_{i}$ the canonical basis of $\mathbb{R}^{N}$. Then $E$ is the matrix of the left-hand side of
\eqref{eq:galerkin}, $Q$ is symmetric, and the coarse step is $\zeta_{0} = - Q \, \mathrm{d} \mathcal{L}_{\theta}$.
The map $\Pi := Q H_{\theta}^{\lambda}$ is the $H_{\theta}^{\lambda}$-orthogonal projection onto
$\operatorname{range}(Z_{\theta})$, and $I - H_{\theta}^{\lambda} Q$ is the transpose of $I - \Pi$ \cite[Lemma 2.1]{Tang2009}.

The coarse step is followed by a step for the derivative
$\mathrm{d} q_{\theta}^{\lambda} (\zeta_{0}) = (I - H_{\theta}^{\lambda} Q) \mathrm{d} \mathcal{L}_{\theta}$ of the model at
$\zeta_{0}$, which vanishes on $\operatorname{range}(Z_{\theta})$. With the exact inverse the second step is
$H_{\theta}^{\lambda}$-orthogonal to $\operatorname{range}(Z_{\theta})$ and the sum is the solution of \eqref{eq:lm}, as
$(H_{\theta}^{\lambda})^{- 1} (I - H_{\theta}^{\lambda} Q) + Q = (H_{\theta}^{\lambda})^{- 1}$. With a
preconditioner $B$ the orthogonality is restored by the projection $I - \Pi$, and the step
is $- B^{\mathrm{mul}} \, \mathrm{d} \mathcal{L}_{\theta}$ with
\begin{equation}\label{eq:Bmul}
B^{\mathrm{mul}} := Q + (I - Q H_{\theta}^{\lambda}) B (I - H_{\theta}^{\lambda} Q) ,
\end{equation}
the balancing preconditioner of \cite{Mandel1993}, there with a nonoverlapping Neumann--Neumann
fine correction and a coarse space of subdomain constants, in the abstract form of
\cite[Section 2.5.2]{Toselli2005} and \cite[Section 2.3]{Tang2009}, with $H_{\theta}^{\lambda}$, $B$ and
$Z_{\theta}$ in the roles of the matrix, the preconditioner and the deflation subspace matrix.

\begin{proposition}\label{prop:Bmul}
Let $B$ be a preconditioner. Then $B^{\mathrm{mul}}$ is a preconditioner, $B^{\mathrm{mul}} H_{\theta}^{\lambda}$ is the
  identity on $\operatorname{range}(Z_{\theta})$, and $B^{\mathrm{mul}} H_{\theta}^{\lambda}$ maps the $H_{\theta}^{\lambda}$-orthogonal complement
  of $\operatorname{range}(Z_{\theta})$ into itself, where it coincides with $(I - \Pi) B H_{\theta}^{\lambda}$. The
  eigenvalue $1$ of $B^{\mathrm{mul}} H_{\theta}^{\lambda}$ has multiplicity at least $N$, and its remaining
  eigenvalues are those of $(I - \Pi) B H_{\theta}^{\lambda}$ on that complement.
\end{proposition}

\begin{proof}
For a covector $\omega$,
  $\omega [B^{\mathrm{mul}} \omega] = \omega [Q \omega] + ((I - H_{\theta}^{\lambda} Q) \omega) [B (I - H_{\theta}^{\lambda} Q) \omega] \ge 0$,
  with equality only if $Z_{\theta}^{T} \omega = 0$ and $(I - H_{\theta}^{\lambda} Q) \omega = 0$, which give
  $\omega = H_{\theta}^{\lambda} Q \omega = 0$. The remaining claims are \cite[Lemma 2.1 and Theorem 3.2]{Tang2009}.
\end{proof}

By Proposition~\ref{prop:Bmul} the coarse space should approximate the images $\mathrm{d}\varphi_{\theta} \xi$ of the
directions $\xi$ of the smallest eigenvalues of $B H_{\theta}^{\lambda}$.

\begin{remark}[cost of the preconditioner]\label{rem:one-solve}
The covectors $H_{\theta}^{\lambda} Z_{\theta}$ are formed once at each $\theta$ to assemble
  $E = Z_{\theta}^{T} (H_{\theta}^{\lambda} Z_{\theta})$ and are stored. An application of $B^{\mathrm{mul}}$ to a
  covector $\omega$ then costs one application of $B$ and two coarse solves, and no product
  with $H_{\theta}^{\lambda}$. The coarse solve $\alpha = E^{- 1} Z_{\theta}^{T} \omega$ gives both
  $Q \omega = Z_{\theta} \alpha$ and $(I - H_{\theta}^{\lambda} Q) \omega = \omega - (H_{\theta}^{\lambda} Z_{\theta}) \alpha$,
  and the second coarse solve gives the projection $I - Q H_{\theta}^{\lambda}$ of
  $B (I - H_{\theta}^{\lambda} Q) \omega$, with
  $Z_{\theta}^{T} H_{\theta}^{\lambda} \xi = (H_{\theta}^{\lambda} Z_{\theta})^{T} \xi$, where
  $((H_{\theta}^{\lambda} Z_{\theta})^{T} \xi)_{i} := (H_{\theta}^{\lambda} Z_{\theta} e_{i}) [\xi]$.
  One coarse solve suffices if the conjugate gradient method starts from the coarse step,
  $\zeta^{(0)} = \zeta_{0} = - Q \, \mathrm{d} \mathcal{L}_{\theta}$, whose residual
  $r^{(0)} = - \mathrm{d} \mathcal{L}_{\theta} - H_{\theta}^{\lambda} \zeta^{(0)} = - (I - H_{\theta}^{\lambda} Q) \mathrm{d} \mathcal{L}_{\theta}$ satisfies
  $Z_{\theta}^{T} r^{(0)} = 0$. By \cite[Theorem 3.4]{Tang2009} the iterates are then those of the
  conjugate gradient method with the adapted deflation preconditioner
  $(I - Q H_{\theta}^{\lambda}) B + Q$, A-DEF2 in the terminology of \cite{Tang2009}, applied in the form
  \begin{equation*}
r \mapsto B r - Z_{\theta} E^{- 1} ((H_{\theta}^{\lambda} Z_{\theta})^{T} B r - Z_{\theta}^{T} r) ,
\end{equation*}
  one application of $B$ and one coarse solve, which is robust to the loss of
  $Z_{\theta}^{T} r = 0$ in floating point \cite[Section 4.6]{Tang2009}. An initial iterate
  $\zeta^{(0)}$ not of this form, for instance the step of the previous Gauss--Newton
  iteration, is corrected once by
  $\zeta^{(0)} \leftarrow \zeta^{(0)} + Q (- \mathrm{d} \mathcal{L}_{\theta} - H_{\theta}^{\lambda} \zeta^{(0)})$, one coarse solve and one
  product with $H_{\theta}^{\lambda}$, after which $Z_{\theta}^{T} r^{(0)} = 0$ holds.
\end{remark}

\begin{definition}\label{def:deflated}
Let $V_{0} \subset U$ be a fixed subspace with $V_{0} \subset T_{\theta}$ for every $\theta$. The
  \emph{two-level Gauss--Newton method} is the iteration $\theta \leftarrow \theta + s \zeta_{\lambda}$, with a
  step length $s$ from a line search, where at
  each $\theta$ the step $\zeta_{\lambda}$ is computed from \eqref{eq:lm} by the conjugate gradient
  method with the preconditioner $B^{\mathrm{mul}}$ of \eqref{eq:Bmul}, with $Z_{\theta} = \mathrm{d}\varphi_{\theta}^{+} W$
  the $K_{\theta}$-orthogonal preimage of $V_{0}$ at the current $\theta$.
\end{definition}

The subspace $V_{0}$ is fixed, while its preimage $Z_{\theta}$ changes with $\theta$ and is
recomputed at each iteration.

\subsection{The kernel}\label{sec:kernel}
For $\xi \in X_{\theta}$ and $\kappa \in K_{\theta}$, $H_{\theta}^{\lambda} (\xi , \kappa) = \lambda \, \xi \cdot \kappa = 0$
for every $\lambda \ge 0$, so $H_{\theta}^{\lambda}$ maps $X_{\theta}$ into the annihilator
$K_{\theta}^{\perp} := \{\omega \in T_{\theta} \mathcal{P}^{*} : \omega [\kappa] = 0 \text{ for all } \kappa \in K_{\theta}\}$
of $K_{\theta}$ and $K_{\theta}$ into the annihilator $X_{\theta}^{\perp}$ of $X_{\theta}$. Since
$\mathrm{d} \mathcal{L}_{\theta} \in K_{\theta}^{\perp}$ by Proposition~\ref{prop:gn}, the solution of \eqref{eq:lm} lies in $X_{\theta}$, and
the question is whether the iterates of the \ac{PCG} method do.
An iterate with a kernel component $\kappa$ has a residual with the component
$H_{\theta}^{\lambda} \kappa = \lambda \, \kappa \cdot (\cdot) \in X_{\theta}^{\perp}$, orthogonal to its
component in $K_{\theta}^{\perp}$ for the Euclidean norm $\lVert \cdot \rVert$ of covectors, so a stopping
criterion $\lVert r \rVert \le \mathrm{tol} \lVert r^{(0)} \rVert$ gives only
$\lvert \kappa \rvert \le \mathrm{tol} \lVert r^{(0)} \rVert / \lambda$, void for the values of $\lambda$ in use, and
no control for $\lambda = 0$. The component $\kappa$ changes $\varphi (\theta)$ to second order
only, but it changes the differential to first order,
$\mathrm{d}\varphi_{\theta + \kappa} = \mathrm{d}\varphi_{\theta} + \mathrm{d}^{2} \varphi_{\theta} [\kappa , \cdot] + O (\lvert \kappa \rvert^{2})$, and
with it the next Gauss--Newton system. We now give sufficient conditions under which the
iteration excludes the component in $K_{\theta}$ by construction.

\begin{proposition}\label{prop:iterates}
Let $Z_{\theta}$ be the $K_{\theta}$-orthogonal preimage, let $B$ map $K_{\theta}^{\perp}$
  into $X_{\theta}$, and let the initial iterate lie in $X_{\theta}$. Then every iterate of the
  conjugate gradient method applied to \eqref{eq:lm} with preconditioner $B^{\mathrm{mul}}$ lies in $X_{\theta}$, for
  every $\lambda \ge 0$.
\end{proposition}

\begin{proof}
The iterates lie in the initial iterate plus the Krylov space generated by $B^{\mathrm{mul}} H_{\theta}^{\lambda}$
  from $B^{\mathrm{mul}}$ applied to the initial residual, a covector in $K_{\theta}^{\perp}$. It
  suffices that $H_{\theta}^{\lambda}$ maps $X_{\theta}$ into $K_{\theta}^{\perp}$, shown above, and that
  $B^{\mathrm{mul}}$ maps $K_{\theta}^{\perp}$ into $X_{\theta}$. For $\omega \in K_{\theta}^{\perp}$,
  $Q \omega = Z E^{- 1} Z^{T} \omega \in \operatorname{range}(Z) \subset X_{\theta}$. Then
  $H_{\theta}^{\lambda} Q \omega \in K_{\theta}^{\perp}$, so $(I - H_{\theta}^{\lambda} Q) \omega \in K_{\theta}^{\perp}$,
  $B (I - H_{\theta}^{\lambda} Q) \omega \in X_{\theta}$ by assumption, and the final factor $(I - Q H_{\theta}^{\lambda})$
  maps $X_{\theta}$ into itself. Hence $B^{\mathrm{mul}} \omega \in X_{\theta}$.
\end{proof}

The proof allows a positive semidefinite $B$ with the same mapping property that is
positive definite on $K_{\theta}^{\perp}$. On the invariant subspace
$X_{\theta}$ the form $H_{\theta}^{\lambda}$ is positive definite, so the iteration is the conjugate
gradient method on $X_{\theta}$ and converges to the unique solution of \eqref{eq:lm} in $X_{\theta}$.

%% file: sections/03_distributed.tex
\section{Distributed neural networks}\label{sec:distributed}
The two-level Gauss--Newton method of Section~\ref{sec:deflation} requires a subspace $V_{0} \subset T_{\theta}$
for every $\theta$, its $K_{\theta}$-orthogonal preimage $Z_{\theta}$, and a preconditioner $B$
that maps $K_{\theta}^{\perp}$ into $X_{\theta}$. For a sum of local networks weighted by a partition
of unity we prove that the kernel and the preimage split along the networks, that the
partition of unity is a coarse space with these properties, and that with a block
preconditioner on patches of neighbouring networks the condition number of
$B^{\mathrm{mul}} H_{\theta}^{\lambda}$ is bounded independently of the number of networks. Every
operation on a local network is independent of the others, and the communication is
between neighbouring networks and through a coarse problem of dimension $N$.

\subsection{The distributed network}\label{sec:dn}
Let $\Omega \subset \mathbb{R}^{d}$ be a bounded Lipschitz domain and let $U$ be a Hilbert space of
functions on $\Omega$, so that the restriction of an element of $U$ to an open subset of
$\Omega$ is defined. Let $\tilde{\Omega}_{1} , \dots , \tilde{\Omega}_{N}$ be open connected Lipschitz subsets
of $\Omega$ that cover it, called the \emph{extended subdomains}, shape regular in the sense
that the constants $C_{P}$ and $C_{S}$ of the Poincaré inequality and of the strip estimate
\eqref{eq:dn-strip} on them are independent of $i$ and $N$, and let $w_{1} , \dots , w_{N}$ be a
partition of unity subordinate to this cover,
\begin{equation}\label{eq:dn-pou}
w_{i} : \Omega \to [0 , 1] \text{ Lipschitz } , \quad \operatorname{supp} w_{i} \subset \overline{\tilde{\Omega}_{i}} , \quad \sum_{i = 1}^{N} w_{i} = 1 \text{ on } \Omega .
\end{equation}
We assume that each weight equals one on a nonempty open set. For each $i$ we call
\begin{equation}\label{eq:dn-core}
\omega_{i} := \operatorname{int} \{x \in \Omega : w_{i} (x) = 1\} \ne \emptyset
\end{equation}
the \emph{core} of $\tilde{\Omega}_{i}$. By \eqref{eq:dn-pou} every other weight vanishes on $\omega_{i}$, so
the cores are pairwise disjoint. We assume that each weight goes from one to zero
in a layer of width $\delta$ along the boundary of its extended subdomain, that is, there
are $\delta > 0$ and $C_{w}$ such that
\begin{equation}\label{eq:dn-delta}
\tilde{\Omega}_{i} \setminus \omega_{i} \subset \{x \in \tilde{\Omega}_{i} : \operatorname{dist} (x , \partial \tilde{\Omega}_{i}) \le \delta\} , \quad \lvert \nabla w_{i} \rvert \le \frac{C_{w}}{\delta} \text{ on } \Omega , \quad i = 1 , \dots , N .
\end{equation}
The partition of unity is thus determined by the cover, the cores and $\delta$. We write $H_{i}$ for the diameter of
$\tilde{\Omega}_{i}$ and $H := \max_{i} H_{i}$.
Every point of $\Omega$ lies in at most $N_{o}$ extended subdomains.

For each $i$ let $U_{i}$ be a Hilbert space of functions on $\tilde{\Omega}_{i}$ containing the
constants and such that multiplication by $w_{i}$, followed by extension by zero, is a
bounded linear map from $U_{i}$ into $U$. The \emph{local network} $i$ is a $C^{1}$ parametrisation
map in the sense of Section~\ref{sec:param},
\begin{equation*}
\varphi_{i} : \mathcal{P}_{i} = \mathbb{R}^{m_{i}} \to U_{i} ,
\end{equation*}
with an output bias, a coordinate $b_{i}$ of $\theta^{i}$ such that
$\varphi_{i} (\theta^{i}) - b_{i} \mathbf{1}$ does not depend on $b_{i}$, with $\mathbf{1}$ the constant
function on $\tilde{\Omega}_{i}$, as for every feed-forward network with an affine output
layer.

\begin{definition}\label{def:dn}
The \emph{distributed network} with local networks $\varphi_{1} , \dots , \varphi_{N}$ and partition of unity
  $w_{1} , \dots , w_{N}$ is the parametrisation map
  \begin{equation}\label{eq:dn-phi}
\varphi : \mathcal{P} = \mathbb{R}^{m} \to U , \quad \varphi (\theta) := \sum_{i = 1}^{N} w_{i} \, \varphi_{i} (\theta^{i}) , \quad \theta = (\theta^{1} , \dots , \theta^{N}) , \quad m = \sum_{i = 1}^{N} m_{i} .
\end{equation}
\end{definition}

We write $R_{i} : \mathbb{R}^{m} \to \mathbb{R}^{m_{i}}$ for the restriction to the parameters of network $i$ and
$R_{i}^{T}$ for the extension by zero. A superscript index on a parameter vector denotes its
restriction to a network, $\theta^{i} := R_{i} \theta$, so that $\theta = \sum_{i} R_{i}^{T} \theta^{i}$,
and the same for the directions, $\xi^{i} := R_{i} \xi$. We write $\mathrm{d}\varphi_{\theta^{i}}$ for the differential of $\varphi_{i}$ at
$\theta^{i}$, and $T_{\theta^{i}} := \mathrm{d}\varphi_{\theta^{i}} (\mathbb{R}^{m_{i}}) \subset U_{i}$, $K_{\theta^{i}} := \ker(\mathrm{d}\varphi_{\theta^{i}})$
and $X_{\theta^{i}} := \{\xi \in \mathbb{R}^{m_{i}} : \xi \cdot \kappa = 0 \text{ for all } \kappa \in K_{\theta^{i}}\}$ are the local tangent space, kernel and complement.
The differential of $\varphi$ at $\theta$ is
\begin{equation}\label{eq:dn-dphi}
\mathrm{d}\varphi_{\theta} \xi = \sum_{i = 1}^{N} w_{i} \, \mathrm{d}\varphi_{\theta^{i}} \xi^{i} ,
\end{equation}
and on the core $\omega_{i}$ it reduces to a single term,
\begin{equation}\label{eq:dn-flat}
(\mathrm{d}\varphi_{\theta} \xi) |_{\omega_{i}} = (\mathrm{d}\varphi_{\theta^{i}} \xi^{i}) |_{\omega_{i}} .
\end{equation}
The output bias gives $\mathrm{d}\varphi_{\theta^{i}} e_{b_{i}} = \mathbf{1}$, with $e_{b_{i}}$ the corresponding
coordinate vector of $\mathbb{R}^{m_{i}}$, and therefore
\begin{equation}\label{eq:dn-bias}
\mathrm{d}\varphi_{\theta} R_{i}^{T} e_{b_{i}} = w_{i} \quad \text{ for every } \theta \in \mathcal{P} .
\end{equation}

\begin{remark}[essential boundary conditions]\label{rem:dirichlet}
Let $U = \{v \in H^{1} (\Omega) : v = 0 \text{ on } \Gamma_{D}\}$ for a part $\Gamma_{D}$ of $\partial \Omega$.
  Assume that every core lies at distance at least $\delta$ from $\Gamma_{D}$, and let
  $\chi : \Omega \to [0 , 1]$ be Lipschitz with $\chi = 0$ on $\Gamma_{D}$, $\chi > 0$ in $\Omega$,
  $\chi = 1$ at distance at least $\delta$ from $\Gamma_{D}$ and $\lvert \nabla \chi \rvert \le C_{w} / \delta$.
  Replacing each $w_{i}$ by $\chi w_{i}$ gives the parametrisation map $\chi \varphi$ with values in
  $U$, differential $\chi \mathrm{d}\varphi_{\theta}$ and the same kernel, since $\chi > 0$. The functions
  $\chi w_{i}$ equal one on $\omega_{i}$, vanish on $\omega_{j}$ for $j \ne i$, are supported in
  $\overline{\tilde{\Omega}_{i}}$ and satisfy $\lvert \nabla (\chi w_{i}) \rvert \le 2 C_{w} / \delta$, which
  is all that the proofs below use of \eqref{eq:dn-pou} and \eqref{eq:dn-delta}. Every statement of this
  section therefore holds for $\chi \varphi$ with $V_{0} = \operatorname{span} \{\chi w_{i}\}$, the same preimage
  $Z_{\theta}$ and $2 C_{w}$ in place of $C_{w}$, in particular Section~\ref{sec:dn-stable}
  with $U = H^{1}_{0} (\Omega)$.
\end{remark}

\subsection{The kernel splits along the networks}\label{sec:dn-kernel}
The kernel $K_{\theta}$ contains $\bigoplus_{i} R_{i}^{T} K_{\theta^{i}}$, since
$\mathrm{d}\varphi_{\theta} R_{i}^{T} \kappa = w_{i} \mathrm{d}\varphi_{\theta^{i}} \kappa$ for $\kappa \in K_{\theta^{i}}$. The reverse
inclusion holds under a unique continuation property of the local tangent spaces.

\begin{definition}\label{def:uc}
The local networks satisfy \emph{unique continuation} at $\theta$ if, for every $i$, a function
  $v$ in the local tangent space $T_{\theta^{i}} = \mathrm{d}\varphi_{\theta^{i}} (\mathbb{R}^{m_{i}})$ with $\nabla v = 0$ on
  $\omega_{i}$ is constant on $\tilde{\Omega}_{i}$.
\end{definition}

\begin{lemma}\label{lem:analytic}
If the activation functions of the local networks are real analytic, then unique
  continuation holds at every $\theta$.
\end{lemma}

\begin{proof}
Each $\partial_{\theta_{k}} \varphi_{i} (\theta^{i})$ is a composition of real analytic functions of
  $x$ and is real analytic on $\mathbb{R}^{d}$, and so is every $v \in T_{\theta^{i}}$ and every component of
  $\nabla v$. A real analytic function on the connected open set $\tilde{\Omega}_{i}$ that
  vanishes on the nonempty open subset $\omega_{i}$ vanishes on $\tilde{\Omega}_{i}$. Applied to
  the components of $\nabla v$ this gives the claim.
\end{proof}

\begin{theorem}\label{thm:split}
Under unique continuation at $\theta$,
  \begin{equation}\label{eq:dn-split}
K_{\theta} = \bigoplus_{i = 1}^{N} R_{i}^{T} K_{\theta^{i}} \quad \text{ and } \quad X_{\theta} = \bigoplus_{i = 1}^{N} R_{i}^{T} X_{\theta^{i}} .
\end{equation}
\end{theorem}

\begin{proof}
Let $\xi \in K_{\theta}$, so that $\mathrm{d}\varphi_{\theta} \xi = 0$ on $\Omega$. By \eqref{eq:dn-flat},
  $\mathrm{d}\varphi_{\theta^{i}} \xi^{i} = 0$ on the core $\omega_{i}$, so its gradient vanishes there. By unique
  continuation, $\mathrm{d}\varphi_{\theta^{i}} \xi^{i}$ is constant on $\tilde{\Omega}_{i}$, and the constant is zero. Hence $\xi^{i} \in K_{\theta^{i}}$ for every
  $i$ and $\xi = \sum_{i} R_{i}^{T} \xi^{i} \in \bigoplus_{i} R_{i}^{T} K_{\theta^{i}}$. The
  reverse inclusion was noted above. The second identity follows by taking Euclidean
  orthogonal complements, since the blocks $R_{i}^{T} \mathbb{R}^{m_{i}}$ are mutually orthogonal.
\end{proof}

The theorem is exact and says nothing about how close to failing unique continuation is.
A local tangent function can be nearly constant on the core and far from constant on
$\tilde{\Omega}_{i} \setminus \omega_{i}$, for instance through a unit saturated on the core, and
if the functions of two neighbouring networks of this kind cancel on their overlap, the
direction is nearly in $K_{\theta}$ without being nearly in $R_{i}^{T} K_{\theta^{i}}$ for either
network. So the numerical kernel, the directions with $\lVert \mathrm{d}\varphi_{\theta} \xi \rVert_{g}$ below
a tolerance, need not split along the networks. Such directions enter the extension
constant of Section~\ref{sec:dn-stable}.

\subsection{The coarse space}\label{sec:dn-coarse}
The coarse space is spanned by the partition of unity,
\begin{equation}\label{eq:dn-V0}
V_{0} := \operatorname{span} \{w_{1} , \dots , w_{N}\} \subset U , \quad W \alpha = \sum_{i = 1}^{N} \alpha_{i} w_{i} .
\end{equation}
The functions $w_{i}$ are linearly independent because the cores are disjoint, so
$\dim V_{0} = N$. This is the partition-of-unity coarse space of two-level
overlapping Schwarz methods, a coarse space of Nicolaides type
\cite{Nicolaides1987,Sarkis2003}, see also \cite[Section 3.10.3]{Toselli2005}.

\begin{proposition}\label{prop:dn-coarse}
Let $\tau_{\theta^{i}} := \mathrm{d}\varphi_{\theta^{i}}^{+} \mathbf{1} \in X_{\theta^{i}}$, the solution of $\mathrm{d}\varphi_{\theta^{i}} \tau = \mathbf{1}$ of minimum
  Euclidean norm.
\begin{enumerate}[label=(\roman*)]
\item $V_{0} \subset T_{\theta}$ for every $\theta \in \mathcal{P}$.
\item Under unique continuation at $\theta$, the $K_{\theta}$-orthogonal preimage of $V_{0}$ is
    \begin{equation}\label{eq:dn-Z}
Z_{\theta} = [R_{1}^{T} \tau_{\theta^{1}} , \dots , R_{N}^{T} \tau_{\theta^{N}}] ,
\end{equation}
    and $\lvert \tau_{\theta^{i}} \rvert \le 1$ for every $i$.
\item The matrix of the coarse problem \eqref{eq:galerkin} is
    \begin{equation}\label{eq:dn-E}
E = (g (w_{i} , w_{j}))_{i , j = 1}^{N} + \lambda \operatorname{diag} (\lvert \tau_{\theta^{1}} \rvert^{2} , \dots , \lvert \tau_{\theta^{N}} \rvert^{2}) .
\end{equation}
\end{enumerate}
\end{proposition}

\begin{proof}
(i) is \eqref{eq:dn-bias}. (ii) $\mathrm{d}\varphi_{\theta} R_{i}^{T} \tau_{\theta^{i}} = w_{i} \mathrm{d}\varphi_{\theta^{i}} \tau_{\theta^{i}} = w_{i}$, so
  \eqref{eq:dn-Z} is a preimage of $V_{0}$. Its range lies in $\bigoplus_{i} R_{i}^{T} X_{\theta^{i}}$, which is
  $X_{\theta}$ by Theorem~\ref{thm:split}, and the $K_{\theta}$-orthogonal preimage is the unique preimage
  with this property. The vector $e_{b_{i}}$ solves $\mathrm{d}\varphi_{\theta^{i}} \tau = \mathbf{1}$ and has unit
  norm, so the minimum-norm solution has norm at most one. (iii) The first term is
  Proposition~\ref{prop:galerkin}. The second is $\lambda \, Z_{\theta}^{T} Z_{\theta}$, which is diagonal because
  the columns of \eqref{eq:dn-Z} have disjoint supports.
\end{proof}

The coarse restriction $Z_{\theta}^{T} \omega$ of a covector has entries
$(R_{i} \omega) [\tau_{\theta^{i}}]$ and the prolongation $Z_{\theta} \alpha$ adds
$\alpha_{i} \tau_{\theta^{i}}$ to block $i$, so $Z_{\theta}$ is never formed and its operations are
local to one network. If $a$ is symmetric, coercive and local and
$(\cdot, \cdot)_{U} = a$, then $g = a$ and $a (w_{i} , w_{j}) = 0$ unless the supports of $w_{i}$
and $w_{j}$ meet, so $E$ is sparse with the adjacency pattern of the extended subdomains,
assembled once, with only its damping term updated with $\lambda$. For a general $g$ the
Riesz map is not local and the coarse form couples all pairs. The difference with the
linear case is that the representation \eqref{eq:dn-Z} of $V_{0}$ in parameter space depends on
$\theta$ and is rebuilt at every iteration.

\begin{remark}[the output bias as a preimage]
The vector $R_{i}^{T} e_{b_{i}}$ is also a preimage of $w_{i}$, and $\varphi$ is affine along it, so
  with this preimage and $\lambda = 0$ the coarse step is the exact minimiser of $\mathcal{L}$ over the coarse
  directions, see Section~\ref{sec:correction}. The solutions of $\mathrm{d}\varphi_{\theta^{i}} \tau = \mathbf{1}$ form
  the affine subspace $e_{b_{i}} + K_{\theta^{i}}$, so the minimum-norm solution is
  $\tau_{\theta^{i}} = P_{X} e_{b_{i}}$ and $e_{b_{i}} - \tau_{\theta^{i}} = P_{K} e_{b_{i}}$, with $P_{X}$ and
  $P_{K}$ the orthogonal projections onto $X_{\theta^{i}}$ and $K_{\theta^{i}}$. Since
  $\lvert e_{b_{i}} \rvert = 1$,
  \begin{equation}\label{eq:dn-bias-kernel}
\lvert e_{b_{i}} - \tau_{\theta^{i}} \rvert^{2} = 1 - \lvert \tau_{\theta^{i}} \rvert^{2} .
\end{equation}
  This quantity vanishes when no other combination of parameters produces a constant
  output to first order, and it grows during training as hidden units become nearly
  constant on their subdomain. Let $Z'_{\theta}$ be the preimage with columns
  $R_{i}^{T} e_{b_{i}}$. Then $Z'_{\theta} = Z_{\theta} + Z_{\theta}^{K}$, where the columns
  $R_{i}^{T} (e_{b_{i}} - \tau_{\theta^{i}})$ of $Z_{\theta}^{K}$ lie in $R_{i}^{T} K_{\theta^{i}} \subset K_{\theta}$.
  The coarse step $Z'_{\theta} \alpha$ has the kernel
  component $Z_{\theta}^{K} \alpha$, of squared norm $\sum_{i} \alpha_{i}^{2} (1 - \lvert \tau_{\theta^{i}} \rvert^{2})$
  since the columns of $Z_{\theta}^{K}$ have disjoint supports. We use $\tau_{\theta^{i}}$, which costs the same.
\end{remark}

\subsection{Patches of networks and the kernel of the computed step}\label{sec:dn-patches}
A \emph{patch} is a set $\mathcal{J}_{p} \subset \{1 , \dots , N\}$, $p = 1 , \dots , P$, of networks whose
extended subdomains form a connected region $G_{p} := \bigcup_{i \in \mathcal{J}_{p}} \tilde{\Omega}_{i}$,
with parameter block $I_{p} := \bigcup_{i \in \mathcal{J}_{p}} I_{i}$, where $I_{i}$ are the indices
of $\theta^{i}$. Every network belongs to at least one patch, a patch contains at most $n_{c}$
networks, and every point of $\Omega$ lies in at most $N_{G}$ patch regions. With
$R_{p} : T_{\theta} \mathcal{P} \to \mathbb{R}^{| I_{p} |}$ the restriction to $I_{p}$ and $R_{p}^{T}$ the extension by
zero, the block preconditioner with exact blocks is
\begin{equation}\label{eq:Bbl}
B_{\mathrm{bl}} := \sum_{p = 1}^{P} R_{p}^{T} (R_{p} H_{\theta}^{\lambda} R_{p}^{T})^{- 1} R_{p} ,
\end{equation}
the additive Schwarz preconditioner of $H_{\theta}^{\lambda}$ in parameter space. For
$\lambda = 0$ the blocks are singular when the patches contain kernel directions, and the
inverse is the pseudo-inverse. The two-level method uses $B^{\mathrm{mul}}$ of \eqref{eq:Bmul} with
$B = B_{\mathrm{bl}}$ and $Z_{\theta}$ of \eqref{eq:dn-Z}.

\begin{proposition}\label{thm:dn-iterates}
Assume unique continuation at $\theta$. Then $B_{\mathrm{bl}}$ maps $X_{\theta}$ into itself
  and is positive definite there for every $\lambda \ge 0$. With the preimage \eqref{eq:dn-Z} and
  an initial iterate in $X_{\theta}$, the
  hypotheses of Proposition~\ref{prop:iterates} hold, so the conjugate gradient method for \eqref{eq:lm} with preconditioner
  $B^{\mathrm{mul}}$ produces iterates in $X_{\theta}$.
\end{proposition}

\begin{proof}
We identify covectors with vectors through the Euclidean inner product of
  Section~\ref{sec:param}, which is the structure that defines $X_{\theta}$, so that the hypothesis of
  Proposition~\ref{prop:iterates} on the preconditioner reads $B_{\mathrm{bl}} X_{\theta} \subset X_{\theta}$.
  By Theorem~\ref{thm:split} every $\kappa \in K_{\theta}$ is $\kappa = \sum_{i} R_{i}^{T} \kappa^{i}$ with
  $\kappa^{i} \in K_{\theta^{i}}$, so its restriction to a patch,
  $R_{p}^{T} R_{p} \kappa = \sum_{i \in \mathcal{J}_{p}} R_{i}^{T} \kappa^{i}$, belongs to $K_{\theta}$. Let
  $K_{\theta , p} := R_{p} K_{\theta} \subset \mathbb{R}^{| I_{p} |}$ and let $X_{\theta , p}$ be its orthogonal
  complement. For $\kappa^{p} \in K_{\theta , p}$, $R_{p}^{T} \kappa^{p} \in K_{\theta}$ by the above, so
  $H_{\theta}^{\lambda} R_{p}^{T} \kappa^{p} = \lambda R_{p}^{T} \kappa^{p}$ and the block
  $H_{\theta , p}^{\lambda} := R_{p} H_{\theta}^{\lambda} R_{p}^{T}$ satisfies $H_{\theta , p}^{\lambda} \kappa^{p} = \lambda \kappa^{p}$. Since $H_{\theta , p}^{\lambda}$ is
  symmetric and maps $K_{\theta , p}$ into itself, it maps $X_{\theta , p}$ into itself, where it
  is positive definite for every $\lambda \ge 0$, so $(H_{\theta , p}^{\lambda})^{- 1}$, or the pseudo-inverse for
  $\lambda = 0$, maps $X_{\theta , p}$ into itself as well. For $\lambda = 0$ the
  positive definiteness on $X_{\theta , p}$ holds because $H_{\theta , p}^{\lambda} (\xi^{p} , \xi^{p}) = \lVert \mathrm{d}\varphi_{\theta} R_{p}^{T} \xi^{p} \rVert_{g}^{2} = 0$
  forces $R_{p}^{T} \xi^{p} \in K_{\theta}$, hence $\xi^{p} \in K_{\theta , p}$, so the kernel of $H_{\theta , p}^{\lambda}$ is
  exactly $K_{\theta , p}$. Let $\xi \in X_{\theta}$. For
  $\kappa^{p} \in K_{\theta , p}$, $R_{p} \xi \cdot \kappa^{p} = \xi \cdot R_{p}^{T} \kappa^{p} = 0$, so
  $R_{p} \xi \in X_{\theta , p}$ and $y := (H_{\theta , p}^{\lambda})^{- 1} R_{p} \xi \in X_{\theta , p}$. For $\kappa \in K_{\theta}$,
  $R_{p}^{T} y \cdot \kappa = y \cdot R_{p} \kappa = 0$ since $R_{p} \kappa \in K_{\theta , p}$. Hence
  $R_{p}^{T} (H_{\theta , p}^{\lambda})^{- 1} R_{p} \xi \in X_{\theta}$ for every $p$, and $B_{\mathrm{bl}} \xi \in X_{\theta}$.
  The operator $B_{\mathrm{bl}}$ is positive definite on $X_{\theta}$, since
  $\xi \cdot B_{\mathrm{bl}} \xi = 0$ forces $R_{p} \xi \in K_{\theta , p}$ for every $p$, hence
  $\xi^{i} \in K_{\theta^{i}}$ for every $i$ by Theorem~\ref{thm:split} and $\xi \in K_{\theta}$. The preimage
  \eqref{eq:dn-Z} is $K_{\theta}$-orthogonal by Proposition~\ref{prop:dn-coarse} (ii), and zero and
  $\zeta_{0} \in \operatorname{range}(Z_{\theta}) \subset X_{\theta}$ are initial iterates in $X_{\theta}$.
\end{proof}

Algorithm~\ref{alg:dgn} satisfies the hypotheses up to machine precision with \emph{exact} patch solves and
the zero iterate corrected by the coarse step. The proposition concerns the exact kernel.
Directions of small but nonzero energy $\lVert \mathrm{d}\varphi_{\theta} \xi \rVert_{g}$ are controlled by
the damping.

\subsection{The method}\label{sec:dn-algorithm}
Algorithm~\ref{alg:dgn} collects the method for the distributed network, one outer iteration at a
point $\theta$ with damping $\lambda$. It is the method used for Section~\ref{sec:experiments}. The realisation of each step with finite elements is
described in Section~\ref{sec:algo}.

{\setlength{\algomargin}{0.5\algomargin}%
\begin{algorithm}[tbp]
\caption{Two-level Gauss--Newton iteration for the distributed network.}
\label{alg:dgn}
\textbf{Input.} $\theta = (\theta^{1} , \dots , \theta^{N})$, $\lambda > 0$, a tolerance $\mathrm{tol}$ for the
  inner solve, patches $\mathcal{J}_{p}$.
\begin{enumerate}[leftmargin=*]
\item \textbf{Local evaluation.} Each network $i$ evaluates $\varphi_{i} (\theta^{i})$ and $\mathrm{d}\varphi_{\theta^{i}}$ on
    $\tilde{\Omega}_{i}$. No communication.
\item \textbf{Residual and covector.} Assemble $\mathcal{R} (\varphi (\theta))$ and its Riesz representative
    $M^{- 1} \mathcal{R} (\varphi (\theta))$, which needs no solve when $g = a$ by Section~\ref{sec:dualnorm}. Form the
    covector $\mathrm{d} \mathcal{L}_{\theta}$ of \eqref{eq:dL} blockwise, $(\mathrm{d} \mathcal{L}_{\theta})_{i} [\xi^{i}] = g (w_{i} \mathrm{d}\varphi_{\theta^{i}} \xi^{i} , e (\theta))$,
    with one exchange between neighbouring networks.
\item \textbf{Coarse preimage.} Each network computes a truncated singular value decomposition of
    $\mathrm{d}\varphi_{\theta^{i}}$ and the vector $\tau_{\theta^{i}} = \mathrm{d}\varphi_{\theta^{i}}^{+} \mathbf{1}$ of Proposition~\ref{prop:dn-coarse}. No communication.
\item \textbf{Coarse operator.} Each network forms the covector $H_{\theta}^{\lambda} R_{i}^{T} \tau_{\theta^{i}}$, a local
    product plus exchanges with its neighbours, and the entries
    $E_{i j} = g (w_{i} , w_{j}) + \lambda \lvert \tau_{\theta^{i}} \rvert^{2} \delta_{i j}$ for the neighbours $j$ of $i$.
    The sparse matrix $E$ is gathered on every process and factorised.
\item \textbf{Block preconditioner.} Each patch $p$ assembles and factorises its block
    $R_{p} H_{\theta}^{\lambda} R_{p}^{T}$ of \eqref{eq:Bbl}.
\item \textbf{Initial iterate.} $\zeta^{(0)} \leftarrow 0$, followed by the coarse correction of
    Remark~\ref{rem:one-solve}, $\zeta^{(0)} \leftarrow \zeta^{(0)} + Q (- \mathrm{d} \mathcal{L}_{\theta} - H_{\theta}^{\lambda} \zeta^{(0)})$, one
    coarse solve. The result is the coarse step $\zeta_{0} = - Q \, \mathrm{d} \mathcal{L}_{\theta}$. It lies
    in $X_{\theta}$ and gives $Z_{\theta}^{T} r^{(0)} = 0$.
\item \textbf{\ac{PCG}} for $H_{\theta}^{\lambda} \zeta = - \mathrm{d} \mathcal{L}_{\theta}$ with
    the preconditioner $B^{\mathrm{mul}}$ of \eqref{eq:Bmul}, $B = B_{\mathrm{bl}}$, started from $\zeta^{(0)}$. A product
    with $H_{\theta}^{\lambda}$ is one forward and one backward pass through every local network
    and one application of $A$, with neighbour exchanges only. One application of the
    preconditioner is $r \mapsto B_{\mathrm{bl}} r - Z_{\theta} E^{- 1} ((H_{\theta}^{\lambda} Z_{\theta})^{T} B_{\mathrm{bl}} r - Z_{\theta}^{T} r)$,
    one patch solve per patch, one reduction of a vector of length $N$ and one coarse solve, valid since
    $Z_{\theta}^{T} r^{(0)} = 0$ by Remark~\ref{rem:one-solve}. Stop when the norm $\langle r, B^{\mathrm{mul}} r \rangle^{1 / 2}$ of the preconditioned residual
    has decreased by the factor $\mathrm{tol}$,
    and set $\zeta := \zeta^{(k)}$.
\item \textbf{Line search and damping.} Evaluate $\mathcal{L} (\theta + s \zeta)$ for a step length $s$
    chosen by the Armijo rule \cite{Armijo1966} (see \cite[Section 3.1]{Nocedal2006}), accept or reject the
    step, and update $\lambda$ by the rule
    of Section~\ref{sec:experiments}.
\item \textbf{Update.} $\theta \leftarrow \theta + s \zeta$.
\end{enumerate}
\end{algorithm}}

By Theorem~\ref{thm:dn-iterates}, with the initial iterate of step 6 every iterate of step 7 lies in
$X_{\theta}$.

\subsection{Condition number of the preconditioner}\label{sec:dn-stable}
We bound the condition number of the preconditioner of Algorithm~\ref{alg:dgn}, $B^{\mathrm{mul}}$ with
$B = B_{\mathrm{bl}}$ and the coarse space \eqref{eq:dn-V0}, for the energy inner product. For the rest of
the section $U = H^{1}_{0} (\Omega)$ and $a$ is symmetric and coercive, with
\begin{equation}\label{eq:dn-a}
c_{a} \lvert v \rvert_{H^{1} (\Omega)}^{2} \le a (v , v) \le C_{a} \lvert v \rvert_{H^{1} (\Omega)}^{2} \quad \forall v \in U ,
\end{equation}
given by the integral over $\Omega$ of a density in $v$, $w$ and their gradients, so that
$a (v , w) = 0$ when $v$ and $w$ have disjoint supports, $U$ is endowed with the energy
inner product $(\cdot, \cdot)_{U} = a$, so that $g = a$, and $\lambda > 0$, so that
$H_{\theta}^{\lambda}$ is an inner product on $T_{\theta} \mathcal{P}$ and the bounds below concern the
whole space. The local
spaces are $U_{i} = H^{1} (\tilde{\Omega}_{i})$.

The following bound is the abstract Schwarz lemma \cite[Theorem 2.7]{Toselli2005}, with the
lower bound of \cite[Lemma 2.5]{Toselli2005} and the colouring upper bound of
\cite[Lemma 2.10 and Section 3.6]{Toselli2005}, for the patch subspaces $\operatorname{range}(R_{p}^{T})$ with
exact solvers. The form is local. If the regions $G_{p}$ and $G_{q}$ are disjoint, the images
$\mathrm{d}\varphi_{\theta} R_{p}^{T} \xi^{p}$ and $\mathrm{d}\varphi_{\theta} R_{q}^{T} \xi^{q}$ have disjoint supports and
$I_{p} \cap I_{q} = \emptyset$, so $H_{\theta}^{\lambda} (R_{p}^{T} \xi^{p} , R_{q}^{T} \xi^{q}) = 0$.
Let $N_{c}$ be the smallest number of colours needed to colour the patches so that the
regions of patches of the same colour are pairwise disjoint. It is bounded in terms of
$N_{G}$ and the shape of the regions.

\begin{lemma}\label{lem:schwarz}
For $\xi \in T_{\theta} \mathcal{P}$, $\xi \ne 0$, let
  \begin{equation}\label{eq:split}
C_{0} (\xi)^{2} := \min_{\xi^{p} \in \mathbb{R}^{| I_{p} |} : \, \xi = \sum_{p = 1}^{P} R_{p}^{T} \xi^{p}} \, \frac{\sum_{p = 1}^{P} H_{\theta}^{\lambda} (R_{p}^{T} \xi^{p} , R_{p}^{T} \xi^{p})}{H_{\theta}^{\lambda} (\xi , \xi)} ,
\end{equation}
  the best constant over the splittings of $\xi$ into pieces supported in the patches, not
  necessarily $\xi^{p} = R_{p} \xi$, and let $C_{0}^{2} := \sup_{\xi \ne 0} C_{0} (\xi)^{2}$. Then the
  eigenvalues of $B_{\mathrm{bl}} H_{\theta}^{\lambda}$ lie in $[C_{0}^{- 2} , N_{c}]$.
\end{lemma}

The coarse correction has to remove the directions with large $C_{0} (\xi)$. With
$B = B_{\mathrm{bl}}$ in \eqref{eq:Bmul} and $V_{0}$ containing their images, Proposition~\ref{prop:Bmul} removes them from the
spectrum, and the bound of Lemma~\ref{lem:schwarz} is needed only on the $H_{\theta}^{\lambda}$-orthogonal
complement of $\operatorname{range}(Z_{\theta})$.

One-level Schwarz preconditioners are not robust with respect to the number of
subdomains because they lack a global exchange of information, as the $H^{- 2}$ growth of
their condition number shows \cite[Section 1.3]{Toselli2005}. The coarse correction on
\eqref{eq:dn-V0} removes this dependence. In addition to $C_{w}$, $N_{o}$, $n_{c}$, $N_{G}$, $H$ and
$\delta$, the bound involves two quantities of the local tangent spaces at $\theta$. The first is the extension constant
\begin{equation}\label{eq:dn-cext}
C_{\mathrm{ext}} (\theta) := \max_{i} \sup \{\frac{\lvert v \rvert_{H^{1} (\tilde{\Omega}_{i})}^{2}}{\lvert v \rvert_{H^{1} (\omega_{i})}^{2}} : v \in T_{\theta^{i}} \setminus \mathbb{R} \mathbf{1}\} ,
\end{equation}
the largest factor by which the energy of a nonconstant local tangent function grows from
the core to the extended subdomain, finite under unique continuation since $T_{\theta^{i}}$
is finite dimensional. The second is
\begin{equation}\label{eq:dn-ct}
C_{t} (\theta)^{2} := \max_{i} \frac{\lvert \tau_{\theta^{i}} \rvert^{2} \lVert \mathrm{d}\varphi_{\theta^{i}} \rVert^{2}}{\lvert \tilde{\Omega}_{i} \rvert} ,
\end{equation}
with $\lVert \mathrm{d}\varphi_{\theta^{i}} \rVert$ the operator norm of $\mathrm{d}\varphi_{\theta^{i}} : \mathbb{R}^{m_{i}} \to L^{2} (\tilde{\Omega}_{i})$
for the Euclidean norm on $\mathbb{R}^{m_{i}}$. The number $\lVert \mathrm{d}\varphi_{\theta^{i}} \rVert / \lvert \tilde{\Omega}_{i} \rvert^{1 / 2}$
is the largest root mean square change of the output of network $i$ per unit change of
its parameters and $1 / \lvert \tau_{\theta^{i}} \rvert$ the same quantity for the direction producing
a unit constant output, so $C_{t} (\theta) \ge 1$ is their ratio, invariant under a rescaling
of the parameters. It bounds the damping term on the coarse components
$\alpha_{i} \tau_{\theta^{i}}$ subtracted from the local directions in the splitting below,
$\sum_{i} \alpha_{i}^{2} \lvert \tau_{\theta^{i}} \rvert^{2} \le C_{t} (\theta)^{2} \lvert \xi \rvert^{2}$. Both constants are
local to one network and do not involve $N$, $H$ or $\delta$.

\begin{proposition}\label{prop:dn-stable}
Assume unique continuation at $\theta$ and let $Z_{\theta}$ be as in \eqref{eq:dn-Z}. There is a
  constant $C_{\mathrm{sd}}$ depending only on $c_{a}$, $C_{a}$, $C_{w}$, $N_{o}$, $n_{c}$ and the constants
  $C_{P}$ and $C_{S}$ of the Poincaré inequality and of the strip estimate \eqref{eq:dn-strip} on the
  extended subdomains such that every $\xi \in T_{\theta} \mathcal{P}$ admits a splitting
  $\xi = Z_{\theta} \alpha + \sum_{p} R_{p}^{T} \xi^{p}$ with
  \begin{equation}\label{eq:dn-stable}
H_{\theta}^{\lambda} (Z_{\theta} \alpha , Z_{\theta} \alpha) + \sum_{p} H_{\theta}^{\lambda} (R_{p}^{T} \xi^{p} , R_{p}^{T} \xi^{p}) \le \max \{C_{\mathrm{sd}} (1 + \frac{H}{\delta}) C_{\mathrm{ext}} (\theta) , \, 2 + 3 C_{t} (\theta)^{2}\} \, H_{\theta}^{\lambda} (\xi , \xi) .
\end{equation}
\end{proposition}

\begin{proof}
Write $f := \mathrm{d}\varphi_{\theta} \xi = \sum_{i} w_{i} f_{i}$ with $f_{i} := \mathrm{d}\varphi_{\theta^{i}} \xi^{i} \in T_{\theta^{i}}$. Let
  $\alpha_{i}$ be the mean of $f_{i}$ over $\tilde{\Omega}_{i}$, the coarse coefficients of the
  splitting, and $\tilde{\xi}^{i} := \xi^{i} - \alpha_{i} \tau_{\theta^{i}}$, so that
  $\mathrm{d}\varphi_{\theta^{i}} \tilde{\xi}^{i} = f_{i} - \alpha_{i}$ and
  \begin{equation*}
\xi = Z_{\theta} \alpha + \sum_{i} R_{i}^{T} \tilde{\xi}^{i} , \quad \mathrm{d}\varphi_{\theta} R_{i}^{T} \tilde{\xi}^{i} = w_{i} (f_{i} - \alpha_{i}) .
\end{equation*}
  Assign each network $i$ to one patch $p (i)$ containing it and let
  $R_{p}^{T} \xi^{p} := \sum_{i : p (i) = p} R_{i}^{T} \tilde{\xi}^{i}$. This is a splitting of the required
  form. By \eqref{eq:Hlam} and \eqref{eq:preimage}, the left-hand side of \eqref{eq:dn-stable} is
  \begin{equation*}
(\lVert W \alpha \rVert_{g}^{2} + \sum_{p} \lVert \mathrm{d}\varphi_{\theta} R_{p}^{T} \xi^{p} \rVert_{g}^{2}) + \lambda (\lvert Z_{\theta} \alpha \rvert^{2} + \sum_{p} \lvert R_{p}^{T} \xi^{p} \rvert^{2}) ,
\end{equation*}
  the energy norms of the coarse and patch functions and $\lambda$ times the Euclidean norms
  of their parameter vectors, the \emph{energy terms} and the \emph{damping terms}, which we bound
  separately.

  \emph{Energy terms.} For $v \in H^{1} (\tilde{\Omega}_{i})$, $\nabla (w_{i} v) = w_{i} \nabla v + v \nabla w_{i}$,
  $0 \le w_{i} \le 1$, and $\nabla w_{i}$ vanishes outside the strip $S_{i} := \tilde{\Omega}_{i} \setminus \omega_{i}$,
  so, by the gradient bound of \eqref{eq:dn-delta} and $(a + b)^{2} \le 2 a^{2} + 2 b^{2}$,
  \begin{equation*}
\lvert w_{i} v \rvert_{H^{1} (\Omega)}^{2} \le 2 \lvert v \rvert_{H^{1} (\tilde{\Omega}_{i})}^{2} + 2 C_{w}^{2} \delta^{- 2} \lVert v \rVert_{L^{2} (S_{i})}^{2} .
\end{equation*}
  The strip $S_{i}$ has width $\delta$ in a domain of diameter $H_{i}$, and for such
  strips
  \begin{equation}\label{eq:dn-strip}
\lVert v \rVert_{L^{2} (S_{i})}^{2} \le C_{S} \delta^{2} ((1 + \frac{H_{i}}{\delta}) \lvert v \rvert_{H^{1} (\tilde{\Omega}_{i})}^{2} + (H_{i} \delta)^{- 1} \lVert v \rVert_{L^{2} (\tilde{\Omega}_{i})}^{2}) ,
\end{equation}
  see \cite[Lemma 3.10]{Toselli2005}, whose proof applies to any strip of width $\delta$ along
  the boundary of a Lipschitz domain. We apply it to $v = f_{i} - \alpha_{i}$, which has
  zero mean on $\tilde{\Omega}_{i}$, so that the Poincaré inequality
  $\lVert f_{i} - \alpha_{i} \rVert_{L^{2} (\tilde{\Omega}_{i})} \le C_{P} H_{i} \lvert f_{i} \rvert_{H^{1} (\tilde{\Omega}_{i})}$
  bounds the last term of \eqref{eq:dn-strip} by $C_{P}^{2} (H_{i} / \delta) \lvert f_{i} \rvert_{H^{1} (\tilde{\Omega}_{i})}^{2}$.
  The three bounds combine, with $\lvert f_{i} - \alpha_{i} \rvert_{H^{1}} = \lvert f_{i} \rvert_{H^{1}}$ and $H_{i} \le H$, into
 
  \begin{equation}\label{eq:dn-piece}
\lvert w_{i} (f_{i} - \alpha_{i}) \rvert_{H^{1} (\Omega)}^{2} \le (2 + 2 C_{w}^{2} C_{S} (1 + (1 + C_{P}^{2}) \frac{H_{i}}{\delta})) \lvert f_{i} \rvert_{H^{1} (\tilde{\Omega}_{i})}^{2} \le C_{1} (1 + \frac{H}{\delta}) \lvert f_{i} \rvert_{H^{1} (\tilde{\Omega}_{i})}^{2}
\end{equation}
  with $C_{1} := 2 + 2 C_{w}^{2} C_{S} (1 + C_{P}^{2})$. For the coarse function,
  $W \alpha = f - \sum_{i} w_{i} (f_{i} - \alpha_{i})$ by linearity, and since every point lies in
  at most $N_{o}$ supports, $\lvert \sum_{i} w_{i} (f_{i} - \alpha_{i}) \rvert_{H^{1}}^{2} \le N_{o} \sum_{i} \lvert w_{i} (f_{i} - \alpha_{i}) \rvert_{H^{1}}^{2}$.
  Hence
  \begin{equation*}
\lvert W \alpha \rvert_{H^{1}}^{2} \le 2 \lvert f \rvert_{H^{1}}^{2} + 2 N_{o} \sum_{i} \lvert w_{i} (f_{i} - \alpha_{i}) \rvert_{H^{1}}^{2} .
\end{equation*}
  The patch pieces satisfy $\lvert \mathrm{d}\varphi_{\theta} R_{p}^{T} \xi^{p} \rvert_{H^{1}}^{2} \le n_{c} \sum_{i : p (i) = p} \lvert w_{i} (f_{i} - \alpha_{i}) \rvert_{H^{1}}^{2}$.
  Summing, using \eqref{eq:dn-a} and \eqref{eq:dn-piece},
  \begin{equation*}
\lVert W \alpha \rVert_{g}^{2} + \sum_{p} \lVert \mathrm{d}\varphi_{\theta} R_{p}^{T} \xi^{p} \rVert_{g}^{2} \le 2 C_{a} \lvert f \rvert_{H^{1}}^{2} + C_{a} (2 N_{o} + n_{c}) C_{1} (1 + \frac{H}{\delta}) \sum_{i} \lvert f_{i} \rvert_{H^{1} (\tilde{\Omega}_{i})}^{2} .
\end{equation*}
  By \eqref{eq:dn-cext} and \eqref{eq:dn-flat}, $\lvert f_{i} \rvert_{H^{1} (\tilde{\Omega}_{i})}^{2} \le C_{\mathrm{ext}} (\theta) \lvert f_{i} \rvert_{H^{1} (\omega_{i})}^{2} = C_{\mathrm{ext}} (\theta) \lvert f \rvert_{H^{1} (\omega_{i})}^{2}$
  when $f_{i}$ is not constant on $\omega_{i}$, and the left-hand side vanishes otherwise by
  unique continuation. The cores are disjoint, so $\sum_{i} \lvert f \rvert_{H^{1} (\omega_{i})}^{2} \le \lvert f \rvert_{H^{1} (\Omega)}^{2} \le c_{a}^{- 1} \lVert f \rVert_{g}^{2}$.
  Inserting this in the previous bound, and using $\lvert f \rvert_{H^{1}}^{2} \le c_{a}^{- 1} \lVert f \rVert_{g}^{2}$,
  $C_{\mathrm{ext}} (\theta) \ge 1$ and $1 + H / \delta \ge 1$ in its first term, the energy terms are
  bounded by $C_{\mathrm{sd}} (1 + \frac{H}{\delta}) C_{\mathrm{ext}} (\theta) \lVert f \rVert_{g}^{2}$
  with $C_{\mathrm{sd}} := C_{a} c_{a}^{- 1} (2 + (2 N_{o} + n_{c}) C_{1})$.

  \emph{Damping terms.} The blocks are disjoint, so
  $\lvert Z_{\theta} \alpha \rvert^{2} = \sum_{i} \alpha_{i}^{2} \lvert \tau_{\theta^{i}} \rvert^{2}$ and
  $\sum_{p} \lvert R_{p}^{T} \xi^{p} \rvert^{2} = \sum_{i} \lvert \xi^{i} - \alpha_{i} \tau_{\theta^{i}} \rvert^{2} \le 2 \lvert \xi \rvert^{2} + 2 \sum_{i} \alpha_{i}^{2} \lvert \tau_{\theta^{i}} \rvert^{2}$.
  By the Cauchy--Schwarz inequality,
  $\alpha_{i}^{2} \le \lvert \tilde{\Omega}_{i} \rvert^{- 1} \lVert f_{i} \rVert_{L^{2} (\tilde{\Omega}_{i})}^{2} \le \lvert \tilde{\Omega}_{i} \rvert^{- 1} \lVert \mathrm{d}\varphi_{\theta^{i}} \rVert^{2} \lvert \xi^{i} \rvert^{2}$,
  so $\sum_{i} \alpha_{i}^{2} \lvert \tau_{\theta^{i}} \rvert^{2} \le C_{t} (\theta)^{2} \lvert \xi \rvert^{2}$ by \eqref{eq:dn-ct}, and the damping
  terms are bounded by $\lambda (2 + 3 C_{t} (\theta)^{2}) \lvert \xi \rvert^{2}$.

  Adding the two bounds and using $H_{\theta}^{\lambda} (\xi , \xi) = \lVert f \rVert_{g}^{2} + \lambda \lvert \xi \rvert^{2}$
  gives \eqref{eq:dn-stable}.
\end{proof}

\begin{theorem}\label{thm:dn-kappa}
Under the assumptions of Proposition~\ref{prop:dn-stable}, with
  $C_{\mathrm{dn}} (\theta)^{2} := \max \{C_{\mathrm{sd}} (1 + \frac{H}{\delta}) C_{\mathrm{ext}} (\theta) , \, 2 + 3 C_{t} (\theta)^{2}\}$
  the constant of \eqref{eq:dn-stable}, the eigenvalues of $B^{\mathrm{mul}} H_{\theta}^{\lambda}$ lie in
  $[C_{\mathrm{dn}} (\theta)^{- 2} , N_{c}]$ and
  \begin{equation}\label{eq:dn-kappa}
\kappa (B^{\mathrm{mul}} H_{\theta}^{\lambda}) \le N_{c} \, C_{\mathrm{dn}} (\theta)^{2} .
\end{equation}
\end{theorem}

\begin{proof}
The statement is the bound of \cite[Theorem 2.13]{Toselli2005} for hybrid two-level
  methods, with the coarse space $\operatorname{range}(Z_{\theta})$ solved exactly and the patch subspaces
  $\operatorname{range}(R_{p}^{T})$ with exact solvers. Its hypotheses are the stable decomposition
  \eqref{eq:dn-stable}, with the constant $C_{\mathrm{dn}} (\theta)^{2}$, and the colouring bound $N_{c}$ of
  Lemma~\ref{lem:schwarz}, which holds on the whole space. By Proposition~\ref{prop:Bmul} the eigenvalue is $1$ on
  $\operatorname{range}(Z_{\theta})$, and on its $H_{\theta}^{\lambda}$-orthogonal complement the eigenvalues lie
  in $[C_{\mathrm{dn}} (\theta)^{- 2} , N_{c}]$. Both bounds contain $1$, since $C_{\mathrm{dn}} (\theta) \ge 1$
  and $N_{c} \ge 1$.
\end{proof}

For $\lambda = 0$ the same bound holds on the invariant subspace $X_{\theta}$ of
Theorem~\ref{thm:dn-iterates}, with pseudo-inverse blocks and without the term $2 + 3 C_{t} (\theta)^{2}$,
since the damping terms of Proposition~\ref{prop:dn-stable} vanish. The cited results apply on $X_{\theta}$,
where $H_{\theta}$ is an inner product, with the patch subspaces $R_{p}^{T} X_{\theta , p}$ of the
proof of Theorem~\ref{thm:dn-iterates}, as kernel components of the pieces contribute nothing to the
form. The bound \eqref{eq:dn-kappa} does not depend on the number of networks or of parameters.
It depends on the geometry through $H / \delta$ and the overlap constants, as in the linear
theory, and on $\theta$ through $C_{\mathrm{ext}} (\theta)$ and $C_{t} (\theta)$ only. For a single
network on the whole domain none of this holds. The kernel has no block structure, the
preimage of a coarse function needs a least-squares solve with the full differential, and
the tangent space has no local decomposition.

%% file: sections/04_realisation.tex
\section{Algorithmic realisation with finite element interpolated networks}\label{sec:algo}
Sections~\ref{sec:gn} to \ref{sec:distributed} leave open the evaluation of the residual, its dual norm and the
differential, that is, the integration of $a$ and $\ell$ against the network and its
tangent functions and the application of the Riesz map. We realise them with \acp{FEINN} \cite{Badia2024,Badia2024compatible,Badia2025adaptive}.
The network is interpolated onto a finite element space $U_{h}$ and every quantity is
computed there, which replaces $\varphi$ by $\varphi_{h} := \pi_{h} \varphi$ and $U$ by $U_{h}$. The analysis
applies to $\varphi_{h}$, except that unique continuation, Definition~\ref{def:uc}, concerns the nodal values on
a core, does not follow from Lemma~\ref{lem:analytic}, and is an assumption, satisfied for generic
parameters. In this section the objects of Sections~\ref{sec:gn} to \ref{sec:distributed} refer to $\varphi_{h}$ and $U_{h}$, so
that $V_{0} = \operatorname{span} \{\pi_{h} w_{i}\} \subset U_{h}$. Other realisations are discussed in Section~\ref{sec:other}.

\subsection{Finite element interpolation}\label{sec:fe}
Let $\mathcal{T}_{h}$ be a shape-regular mesh of $\Omega$ with mesh size $h$, the largest diameter of its cells, $\tilde{U}_{h}$ the Lagrangian finite element
space of a fixed polynomial degree on $\mathcal{T}_{h}$, and $U_{h} := \tilde{U}_{h} \cap U$ the subspace with zero trace
on $\Gamma_{D}$. Let $\psi_{1} , \dots , \psi_{n}$ be the nodal basis of $U_{h}$ with nodes
$x_{1} , \dots , x_{n}$, the free nodes, and let $\pi_{h} : C (\overline{\Omega}) \to U_{h}$ be the
interpolation at the free nodes, $\pi_{h} v := \sum_{j} v (x_{j}) \psi_{j}$, which vanishes on
$\Gamma_{D}$. Inhomogeneous Dirichlet data are imposed through a lifting $\overline{u}_{h} \in \tilde{U}_{h}$
interpolated on $\Gamma_{D}$. The Galerkin problem on $U_{h}$ is \eqref{eq:weak} with $U_{h}$ in place
of $U$ and $\ell (v) - a (\overline{u}_{h} , v)$ in place of $\ell (v)$, and we assume that it
satisfies the discrete inf-sup condition with a constant $\beta$ independent of $h$
\cite{Badia2024}. Every statement of Section~\ref{sec:gn} holds on $U_{h}$ with $\beta$ in place of $\beta_{0}$. A Petrov--Galerkin test space is possible and changes
only the matrices below \cite{Badia2024}.

We identify $v_{h} \in U_{h}$ with its nodal vector $v \in \mathbb{R}^{n}$ and covectors in $U_{h}'$ with
their values on the basis. The matrices
\begin{equation}\label{eq:matrices}
A_{j k} := a (\psi_{k} , \psi_{j}) , \quad b_{j} := \ell (\psi_{j}) - a (\overline{u}_{h} , \psi_{j}) , \quad M_{j k} := (\psi_{k}, \psi_{j})_{U}
\end{equation}
are the stiffness matrix, the load vector and the matrix of the Riesz map, for which we
keep the letter $M$. The residual of $v_{h}$, the restriction of \eqref{eq:residual} to $U_{h}$, is the vector
$r := A v - b$, up to sign, and its dual norm is
\begin{equation}\label{eq:dual-discrete}
\lVert \mathcal{R} (v_{h}) \rVert_{U_{h}'}^{2} = r^{T} M^{- 1} r ,
\end{equation}
the squared dual norm loss of \cite{Badia2024}. In the symmetric coercive case with the energy
inner product, $M = A$ and \eqref{eq:dual-discrete} equals $2 J (v_{h})$ plus a constant, with
$J (v_{h}) = \frac{1}{2} v^{T} A v - b^{T} v$ the Ritz energy, as in \eqref{eq:ritz}. Then no solve with $M$ is
needed, neither for the loss nor for its derivatives. For other inner products
$M^{- 1}$ is applied by a sparse direct solver or replaced by one cycle of algebraic
multigrid, which is spectrally equivalent and keeps \eqref{eq:g-equiv} with modified constants
\cite{Badia2024}.

Let $\varphi$ be the parametrisation map of Section~\ref{sec:param}, the network as a function on
$\Omega$. The interpolated parametrisation map is $\varphi_{h} (\theta) := \pi_{h} \varphi (\theta)$, with
nodal vector $u (\theta) \in \mathbb{R}^{n}$, $u_{j} (\theta) = \varphi (\theta) (x_{j})$. The interpolation is a
bounded linear map from $C (\overline{\Omega})$ into $U_{h}$, so $\varphi_{h}$ is $C^{1}$ for
activation functions in $C^{1}$, since no derivative in $x$ is taken. Its differential is
the Jacobian
\begin{equation}\label{eq:D}
D (\theta) := \frac{\partial u}{\partial \theta} \in \mathbb{R}^{n \times m} , \quad \mathrm{d} \varphi_{h , \theta} \xi = D (\theta) \xi ,
\end{equation}
whose columns are the nodal vectors of the tangent functions $\pi_{h} \partial_{\theta_{k}} \varphi (\theta)$.
The covector \eqref{eq:dL} and the Gauss--Newton form \eqref{eq:H} are
\begin{equation}\label{eq:discrete-gn}
\mathrm{d} \mathcal{L}_{\theta} = D^{T} A^{T} M^{- 1} r , \quad H_{\theta} = D^{T} A^{T} M^{- 1} A D ,
\end{equation}
with $r = A u (\theta) - b$, and in the energy case $\mathrm{d} \mathcal{L}_{\theta} = D^{T} r$ and
$H_{\theta} = D^{T} A D$.

\subsection{The inner solve}\label{sec:matrix-free}
The damped system \eqref{eq:lm} is solved by the conjugate gradient method with the
preconditioner $B^{\mathrm{mul}}$, step 7 of Algorithm~\ref{alg:dgn}. The method needs two operations, the
action $\xi \mapsto H_{\theta}^{\lambda} \xi$ of the operator and the application of the
preconditioner. The first is matrix-free. Neither $D$ nor $H_{\theta}$ is formed, and the
forms \eqref{eq:discrete-gn} are evaluated from right to left.
\begin{enumerate}
\item $D \xi$ is one forward-mode pass through the network at the free nodes, with tangent
  $\xi$.
\item $A (D \xi)$ is one sparse matrix-vector product. The matrix $A$ is assembled once, since
  the residual is affine in $u$.
\item $M^{- 1} (A D \xi)$ is one solve with the Riesz matrix, or one multigrid cycle. It is
  skipped in the energy case, together with the product with $A^{T}$ that follows it.
\item $D^{T} (\cdot)$ is one reverse-mode pass through the network. The pullback is set up once
  per outer iteration and reused at every inner iteration.
In the energy case a product with $H_{\theta}$ is one forward pass, one sparse product and
one reverse pass, with no solve. The covector $\mathrm{d} \mathcal{L}_{\theta}$ is one reverse pass applied
to $r$, and the loss value needed by the line search is the Ritz energy, one product with
$A$. With a general $M$ every product and every loss evaluation contains a Riesz solve,
which then dominates the cost.
\end{enumerate}

The application of $B^{\mathrm{mul}}$ is not matrix-free. The patch blocks $R_{p} H_{\theta}^{\lambda} R_{p}^{T}$
of $B_{\mathrm{bl}}$, the coarse vectors $\tau_{\theta^{i}}$ and the coarse matrix $E$ are assembled
explicitly at each outer iteration from the local Jacobians $D_{i}$ and the local rows of
$A$, and the blocks and $E$ are factorised. The blocks are dense and of a size
independent of $N$, and $E$ is a sparse $N \times N$ matrix with a bounded number of
entries per row. Their construction is described in Section~\ref{sec:precond-dist}.

\subsection{The distributed realisation}\label{sec:dist}
The domain $\Omega$ is a box, the mesh is Cartesian, and the subdomains are the
$N = N_{1} \times \cdots \times N_{d}$ boxes of a Cartesian partition of the mesh, one per
process and one local network per process. The extended subdomain $\tilde{\Omega}_{i}$ is the
union of the cells owned by process $i$ and of $n_{g} \ge 1$ layers of ghost cells owned by its
neighbours, so that two neighbours share $2 n_{g}$ cell layers. The weight $w_{i}$ equals one on
the owned cells outside the shared regions and decreases from one to zero across a shared
region as a function of the coordinate across it, linearly, which gives a Lipschitz weight,
or as $\cos^{2}$ of that coordinate times $\pi / 2$, which gives a weight in $C^{1} (\Omega)$,
with products of the one-dimensional profiles where several regions meet. Then
\eqref{eq:dn-delta} holds with $\delta = 2 n_{g} h$ and $C_{w} = 1$ or $C_{w} = \pi / 2$, the core
$\omega_{i}$ is the set of owned cells at distance at least $n_{g}$ cells from the subdomain
boundary, and $\sum_{i} w_{i} = 1$ at every free node.

The local network $\varphi_{i} (\theta^{i})$ of Section~\ref{sec:dn} is evaluated at the free nodes of
$\tilde{\Omega}_{i}$, after the affine map that sends the bounding box of $\tilde{\Omega}_{i}$ to
$[0 , 1]^{d}$, so that every local network is trained on the same reference domain. The
interpolated distributed network is
\begin{equation}\label{eq:u-dist}
\varphi_{h} (\theta) = \pi_{h} \varphi (\theta) = \sum_{i = 1}^{N} \pi_{h} (w_{i} \, \varphi_{i} (\theta^{i})) ,
\end{equation}
with $\varphi$ the distributed network \eqref{eq:dn-phi}. Its nodal vector $u (\theta)$ has entries
$w_{i} (x_{j}) \varphi_{i} (\theta^{i}) (x_{j})$ summed over the networks whose extended subdomains contain
$x_{j}$, and it is assembled by one exchange between neighbouring processes at the nodes
they share. Interpolation at the free nodes imposes the Dirichlet condition on $u_{h} (\theta)$
through the finite element space and the lifting, not on the network. Each term of
\eqref{eq:u-dist} vanishes on $\Gamma_{D}$, the coarse functions $\pi_{h} w_{i}$ vanish there as well,
and the values of the local networks on $\Gamma_{D}$ do not enter. No cut-off function is
needed, as in Remark~\ref{rem:dirichlet}, since the essential boundary condition is not imposed
strongly on the network but is learned by it through the loss, as in \acp{FEINN} \cite{Badia2024}.

The local Jacobian $D_{i} (\theta^{i}) \in \mathbb{R}^{n_{i} \times m_{i}}$, with $n_{i}$ the number of free nodes
of $\tilde{\Omega}_{i}$, is the matrix of $\pi_{h} \mathrm{d}\varphi_{\theta^{i}}$. It is formed explicitly by forward-mode
differentiation, one column per parameter, with no communication. The global Jacobian is
\begin{equation}\label{eq:D-dist}
D (\theta) = [\operatorname{diag} (w_{1}) D_{1} , \dots , \operatorname{diag} (w_{N}) D_{N}] ,
\end{equation}
with the rows of shared nodes summed over the processes that share them, and it is not
formed. The product $D \xi$ is the local forward pass of every network followed by the
exchange of \eqref{eq:u-dist}, and $D^{T} v$ is the exchange followed by the local reverse passes.
The sparse product with $A$ is the usual distributed finite element product with one
neighbour exchange. A product with $H_{\theta}$ in the energy case therefore costs the two
local passes, the local sparse product and four neighbour exchanges, and nothing global.

\subsection{Preconditioners}\label{sec:precond-dist}
The patches are the vertex patches of the Cartesian grid of subdomains, as for the
vertex-patch smoothers of geometric multigrid \cite{Arnold2000}, the $2^{d}$ subdomains that share
the upper vertex of a subdomain, clipped at the domain boundary, one patch per process.
The block $H_{\theta , p}^{\lambda} := R_{p} H_{\theta}^{\lambda} R_{p}^{T}$ is assembled from the pair
blocks $D_{r}^{T} A D_{s}$ of the networks $r , s$ of the patch, accumulated over the owned rows
of $A$ of every process whose stencil meets both supports. This takes one exchange of
parameters between neighbours, after which each process differentiates its neighbours'
networks at its own nodes, and two exchanges of the pair blocks, to their owner and to the
owner of the patch, which factorises the block by a dense Cholesky factorisation, redone
without reassembly when $\lambda$ changes. An application of $B_{\mathrm{bl}}$ sends the residual
blocks to the patch owners and returns the corrections.

The coarse vector $\tau_{\theta^{i}}$ of Proposition~\ref{prop:dn-coarse} is computed by a singular value
decomposition of $D_{i}$ truncated at $\sqrt{\varepsilon_{\mathrm{mach}}}$ times the largest singular
value, as the minimum-norm solution of $D_{i} \tau = \mathbf{1}$ in the span of the right
singular vectors kept, the numerical complement $X_{\theta^{i}}$, normalised to unit length,
which leaves the coarse correction unchanged. The covectors $H_{\theta}^{\lambda} R_{i}^{T} \tau_{\theta^{i}}$
of Remark~\ref{rem:one-solve} and the entries $E_{i j} = g (\pi_{h} w_{i} , \pi_{h} w_{j})$ are computed by the
processes whose owned rows meet the support of $w_{i}$, with one exchange of the coarse
vectors and one of the contributions. The matrix $E$, with the adjacency pattern of the
subdomains, nine entries per row in two dimensions, is gathered on every process by one
collective and factorised redundantly by a sparse Cholesky factorisation, with only its
diagonal updated when $\lambda$ changes. The collective operations of one conjugate
gradient iteration are the reductions of its inner products and the one reduction of the
one-solve form of Remark~\ref{rem:one-solve}, all of length at most $N$, and the rest is communication
between neighbours.

The numerical kernel replaces the exact one in every statement of Section~\ref{sec:distributed}. The
coarse vectors lie in the numerical complement by construction, the exact patch solves
preserve it up to the truncation tolerance, and the initial iterate is the coarse step,
so the computed step lies in it up to that tolerance.

\subsection{Other realisations}\label{sec:other}
Any discretisation that provides the integration of the forms, the Riesz map and the
tangent evaluation fits Sections~\ref{sec:gn} to \ref{sec:distributed}. A variational network with quadrature and a
finite element test space, as the robust variational networks of \cite{Rojas2024}, uses the
network as trial function, evaluates the residual against the test basis by quadrature
and takes for $M$ the Gram matrix of the test space. The forms \eqref{eq:discrete-gn} hold with
the Jacobian of the residual in place of $A D$, and every product with $H_{\theta}$ and every
loss evaluation contains a solve with the Gram matrix, factorised once since it does not
depend on $\theta$. In the proposed method the residual is $r = A u - b$ with $u$ a finite
element vector, so in the energy case $A^{T} M^{- 1} A = A$, no solve appears, and the coarse
matrix and the patch blocks are local. The Gram solve is global, so for a variational
network the coarse form couples all pairs and the patch blocks are not local, as noted in
Section~\ref{sec:dn-coarse} for a nonlocal $g$.

%% file: sections/05_experiments.tex
\section{Numerical experiments}\label{sec:experiments}
We assess the accuracy and the weak scalability of the two-level Gauss--Newton
method of Section~\ref{sec:dn-algorithm} realised with finite element interpolated networks as in
Section~\ref{sec:algo}. In weak scaling the mesh resolution and the number of subdomains $N$, and with
it the number of local networks and of parameters, grow in the same proportion, so that
the ratio $H / h$ of the subdomain size $H$ to the mesh size $h$ is fixed. Here $H$ is the
side of the subdomain boxes of Section~\ref{sec:dist}, so that the extended subdomains of Section~\ref{sec:dn} are
boxes of side $H + \delta$.

We consider a Poisson problem, with symmetric coercive form and the Ritz energy as loss,
and a convection--diffusion--reaction problem, with nonsymmetric form and the squared
discrete dual norm of the residual as loss. The data are manufactured from exact
solutions, so that the errors are computed exactly, and for the Poisson problem the exact
solutions include multiscale ones combining several frequencies.

\subsection{Setting}\label{sec:exp-setting}
We report the errors of two approximants of $u^{*}$ at the computed parameters
$\theta$: the finite element approximant
$u_{h} (\theta) := \varphi_{h} (\theta) + \overline{u}_{h} \in \tilde{U}_{h}$, the interpolation of the
distributed network onto $U_{h}$ plus the lifting of the Dirichlet data of Section~\ref{sec:fe}, and the
distributed network $\varphi (\theta)$ of \eqref{eq:dn-phi} itself, and we compare them with those of
the Galerkin solution on $U_{h}$, the \ac{FEM} solution. For an approximant $v$, either of the
two, the relative errors are
\begin{equation}\label{eq:exp-errors}
\varepsilon_{L^{2}} (v) := \frac{\lVert u^{*} - v \rVert_{L^{2} (\Omega)}}{\lVert u^{*} \rVert_{L^{2} (\Omega)}} , \quad \varepsilon_{H^{1}} (v) := \frac{\lVert u^{*} - v \rVert_{H^{1} (\Omega)}}{\lVert u^{*} \rVert_{H^{1} (\Omega)}} ,
\end{equation}
where
\begin{equation*}
\lVert v \rVert_{L^{2} (\Omega)} := (\int_{\Omega} \lvert v \rvert^{2})^{1 / 2} , \quad \lVert v \rVert_{H^{1} (\Omega)} := (\int_{\Omega} \lvert v \rvert^{2} + \lvert \nabla v \rvert^{2})^{1 / 2} .
\end{equation*}
The integrals are computed on the cells of $\mathcal{T}_{h}$ with Gaussian quadrature of
degree at least $6 k + 1$, with $k$ the polynomial degree of $\tilde{U}_{h}$, so that the
quadrature error is negligible.

Unless otherwise stated, all local networks $\varphi_{i}$ share the same architecture, a fully
connected feed-forward network with a single hidden layer of 10 neurons and the $\tanh$
activation function, and an affine output layer with one neuron and no activation, which
provides the output bias assumed in Section~\ref{sec:dn}. Each local network therefore has
$m_{i} = (d + 1) \cdot 10 + (10 + 1) = 41$ parameters for $d = 2$, and the distributed network has
$m = 41 N$ parameters, which ranges from 1968 for $N = 48$ to 125,952 for
$N = 3072$ subdomains in the experiments below. The weights are initialised with the
Glorot uniform distribution \cite{Glorot2010} and the biases with zero, with the same fixed seed
for all local networks. The local networks are deliberately shallow and small, so
that the number of parameters of the distributed network grows with the number of
subdomains, and with the mesh resolution, rather than with their depth or width.

All results are obtained with one fixed seed. The convergence of Algorithm~\ref{alg:dgn} depends on the
initialisation. The speed of convergence, and with it the accuracy reached within a fixed
number of iterations, varies from seed to seed, while the accuracy eventually reached is
less sensitive to it. A study over several seeds for every configuration would multiply
the cost of runs that use up to 64 compute nodes, so we have repeated a subset of them
with other seeds, with results representative of those reported.

The remaining choices of Algorithm~\ref{alg:dgn} are as follows. The damping starts at $\lambda = 1$. In
step 8 the step length $s$ is chosen by backtracking from $s = 1$, halving $s$ until the
Armijo condition \cite{Armijo1966} (see \cite[Section 3.1]{Nocedal2006}) with constant $10^{- 4}$ holds, for at most 20 trials. If the
condition holds, the step is accepted and, when $s \ge 1 / 2$, $\lambda$ is divided by 10,
with a floor of $10^{- 12}$, while it is left unchanged when the step needed more
backtracking. If it fails, the step is rejected, $\lambda$ is multiplied by 10, and steps
6 and 7 are repeated at the same $\theta$. The inner \ac{PCG} solver of step 7 starts from the coarse step of step 6, that is, from zero followed by
the coarse correction, at every outer iteration and after every rejection, without
reusing the solution of the previous solve. It stops when the norm of the preconditioned
residual, $\langle r^{(k)}, B^{\mathrm{mul}} r^{(k)} \rangle^{1 / 2}$, has been reduced by the factor
$\mathrm{tol} = 10^{- 6}$ with respect to that of the initial iterate, or after 1000
iterations. The outer iteration stops when the Euclidean norm of the gradient falls
below $10^{- 8}$, or after a prescribed number of iterations, which is 1000 unless
otherwise stated.

The method is implemented in the Julia programming language \cite{Bezanson2017}, version 1.10.11.
Message passing among processes relies on MPI.jl \cite{Byrne2021} (v0.20.29) on top of Intel MPI
(v2021.10.0). The distributed finite element computations, that is, the distributed mesh,
the finite element spaces, the interpolation onto them and the integration of the forms,
are handled by GridapDistributed \cite{GridapDistributed2022} (v0.4.17), the distributed-memory
extension of Gridap \cite{Gridap2020,Gridap2022} (v0.20.10). The local networks are built with
Flux \cite{Flux2018,FluxOSS2018} (v0.16.10), and their derivatives with respect to the
parameters and the inputs are computed with Zygote \cite{Zygote2018} (v0.6.77) and ChainRules
(v1.74.6). The parameter vectors are distributed among the processes and operated on with
ScaLAPACK \cite{Blackford1997} (v2.2.2). The action of the inverse of the Riesz map $M^{- 1}$ is
computed with the sparse direct solver MUMPS \cite{Amestoy2001}, accessed
through PETSc \cite{PETScManual} (v3.19.5) and GridapPETSc (v0.5.8). It is only needed
for the convection--diffusion--reaction problem, since for the Poisson problem with the
Ritz energy $M = A$, see Section~\ref{sec:fe}. All computations are
performed in IEEE double precision arithmetic.

The experiments were run on Gadi, the supercomputer of the \ac{NCI} in Australia, on the partition of 3024 compute nodes with two
24-core Intel Xeon Platinum 8274 (Cascade Lake) processors at 3.2 GHz and 192 GB of memory
each, interconnected by a Mellanox HDR InfiniBand network in a Dragonfly+ topology. We run one MPI
process per core and per subdomain, with 48 processes per node, so that the experiments
with $N = 48$ to $N = 3072$ subdomains use from 1 to 64 full nodes. MUMPS, in
contrast, runs on a subset of $N / 48$ processes, one per node, that is, on 1, 4, 16 and
64 processes for $N = 48$, 192, 768 and 3072, respectively. To this end, $M$ is
redistributed to these processes with the PCTELESCOPE preconditioner of PETSc, which
also gathers the right-hand side and scatters the solution of every solve with $M$.

\subsection{Poisson problem}\label{sec:exp-poisson}
\subsubsection{Problem definition}\label{sec:exp-poisson-def}
We consider the Poisson problem with Dirichlet boundary conditions, non-homogeneous in
general, on the
unit square $\Omega = (0 , 1)^{2}$: find $u^{*}$ such that
\begin{equation}\label{eq:exp-poisson}
- \Delta u^{*} = f \text{ in } \Omega , \quad u^{*} = u_{D} \text{ on } \partial \Omega .
\end{equation}
The source term $f$ and the boundary data $u_{D}$ are computed from the exact solutions given
below. In the setting of Section~\ref{sec:setting}, $\Gamma_{D} = \partial \Omega$, $U = H^{1}_{0} (\Omega)$,
$a (u , v) = \int_{\Omega} \nabla u \cdot \nabla v$ and $\ell (v) = \int_{\Omega} f v$, with
the Dirichlet data imposed through the lifting $\overline{u}_{h}$ of Section~\ref{sec:fe}. The form $a$
is symmetric and coercive on $U$, and we take the energy inner product
$(u, v)_{U} = a (u , v)$, so that the loss is the Ritz energy of \eqref{eq:ritz}. For the
finite element approximant $u_{h} (\theta) = \varphi_{h} (\theta) + \overline{u}_{h}$, the loss is the
Ritz energy $J$ of the Galerkin problem on $U_{h}$ of Section~\ref{sec:fe},
\begin{equation}\label{eq:exp-poisson-ritz}
J (\varphi_{h} (\theta)) = \frac{1}{2} \int_{\Omega} \lvert \nabla \varphi_{h} (\theta) \rvert^{2} - \int_{\Omega} f \, \varphi_{h} (\theta) + \int_{\Omega} \nabla \overline{u}_{h} \cdot \nabla \varphi_{h} (\theta) .
\end{equation}

The mesh $\mathcal{T}_{h}$ is a Cartesian mesh of $\Omega$, and $\tilde{U}_{h}$ is the space of
continuous Lagrangian finite elements of degree $k = 1$ on $\mathcal{T}_{h}$, that is,
continuous piecewise bilinear functions. The subdomains are the $N = N_{1} \times N_{2}$ boxes of a Cartesian partition of
$\mathcal{T}_{h}$, see Section~\ref{sec:dist}, each made of $H / h \times H / h$ cells. We consider
$H / h \in \{10 , 20 , 30 , 40\}$. For each value of $H / h$ we take
$N_{1} \times N_{2} \in \{8 \times 6 , 16 \times 12 , 32 \times 24 , 64 \times 48\}$, that is,
$N =$ 48, 192, 768 and 3072, so that the mesh grows from
$8 H / h \times 6 H / h$ to $64 H / h \times 48 H / h$ cells, the largest one being
2560 $\times$ 1920 cells for $H / h = 40$.

The overlap width $\delta = 2 n_{g} h$ of Section~\ref{sec:dist} is taken as a fixed fraction of the
subdomain size, independent of $h$. We consider $\delta = H / 5$ and $\delta = 2 H / 5$, that
is, $n_{g} = H / (10 h)$ and $n_{g} = H / (5 h)$ ghost layers, which gives $n_{g} \in \{1 , 2 , 3 , 4\}$
and $n_{g} \in \{2 , 4 , 6 , 8\}$ for $H / h \in \{10 , 20 , 30 , 40\}$.

\begin{figure}[tbp]
\centering
\includegraphics[width=\textwidth]{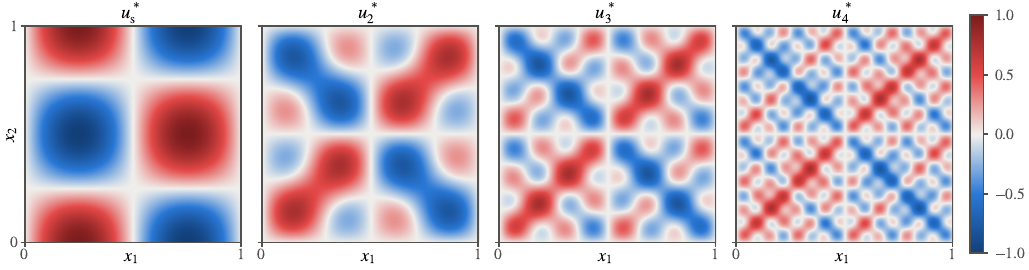}
\caption{Exact solutions of the Poisson problem on $\Omega = (0 , 1)^{2}$: the single-frequency solution $u^{*}_{\mathrm{s}}$ of \eqref{eq:exp-poisson-single} and the multi-frequency solutions $u^{*}_{n_{f}}$ of \eqref{eq:exp-poisson-multi} for $n_{f} = 2 , 3 , 4$.}
\label{fig:poisson-exact}
\end{figure}

We consider two families of exact solutions. The first has a single frequency,
\begin{equation}\label{eq:exp-poisson-single}
u^{*}_{\mathrm{s}} (x) = \sin (2 \pi x_{1}) \cos (2 \pi x_{2}) ,
\end{equation}
which does not vanish on the bottom and top sides of $\Omega$, so that the boundary data $u_{D}$
is not zero. The second is the multi-scale solution of \cite[Section 3.1.2]{Dolean2024}, which
combines $n_{f}$ frequencies that double from one term to the next,
\begin{equation}\label{eq:exp-poisson-multi}
u^{*}_{n_{f}} (x) = \frac{1}{n_{f}} \sum_{j = 1}^{n_{f}} \sin (2^{j} \pi x_{1}) \sin (2^{j} \pi x_{2}) , \quad n_{f} \in \{2 , 3 , 4\} ,
\end{equation}
whose highest frequency is $2^{n_{f}} \pi$ in each direction, up to $16 \pi$ for $n_{f} = 4$.
The factor $1 / n_{f}$ keeps the amplitude of $u^{*}_{n_{f}}$ bounded by one independently of
$n_{f}$. Every term of \eqref{eq:exp-poisson-multi} vanishes on $\partial \Omega$, so $u_{D} = 0$ for
these solutions. The four exact solutions are shown in Figure~\ref{fig:poisson-exact}.

\subsubsection{Single-frequency solution}\label{sec:exp-poisson-single}
\begin{figure}[tbp]
\centering
\includegraphics[width=\textwidth]{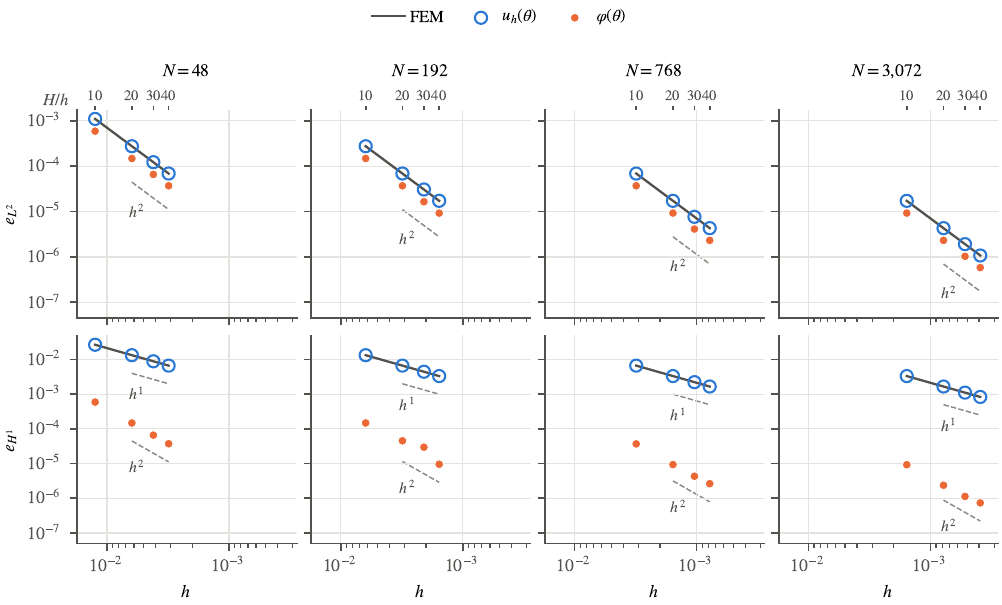}
\caption{Relative $L^{2}$ (top) and $H^{1}$ (bottom) errors of the \ac{FEM} solution, of $u_{h} (\theta)$ and of $\varphi (\theta)$ against $h$, for the single-frequency solution \eqref{eq:exp-poisson-single}, with overlap $\delta / H = 1 / 5$. Each column has a fixed number of subdomains $N$, with $H / h$ given on top. All panels share the same $h$ axis.}
\label{fig:poisson-single-h}
\end{figure}

Figure~\ref{fig:poisson-single-h} shows the errors after 1000 outer iterations against $h$ for
$\delta / H = 1 / 5$. Each column corresponds to a fixed number of subdomains $N$ and a
refinement of the subdomains, $H / h \in \{10 , 20 , 30 , 40\}$. The largest problem,
$N = 3072$ and $H / h = 40$, has about 4.9 million finite element degrees of freedom and
$m =$ 125,952 parameters. The finite element approximant $u_{h} (\theta)$ matches the \ac{FEM}
solution in all cases, to within 0.2\% in $L^{2}$, so that Algorithm~\ref{alg:dgn} recovers the Galerkin
solution in $U_{h}$. The distributed network $\varphi (\theta)$ is more accurate than the \ac{FEM}
solution: its $L^{2}$ error is about half that of the \ac{FEM} solution, and its $H^{1}$ error,
which is not limited by the piecewise bilinear approximation of $U_{h}$, is between 45 and
1100 times smaller and decays approximately as $h^{2}$.

\begin{figure}[tbp]
\centering
\includegraphics[width=\textwidth]{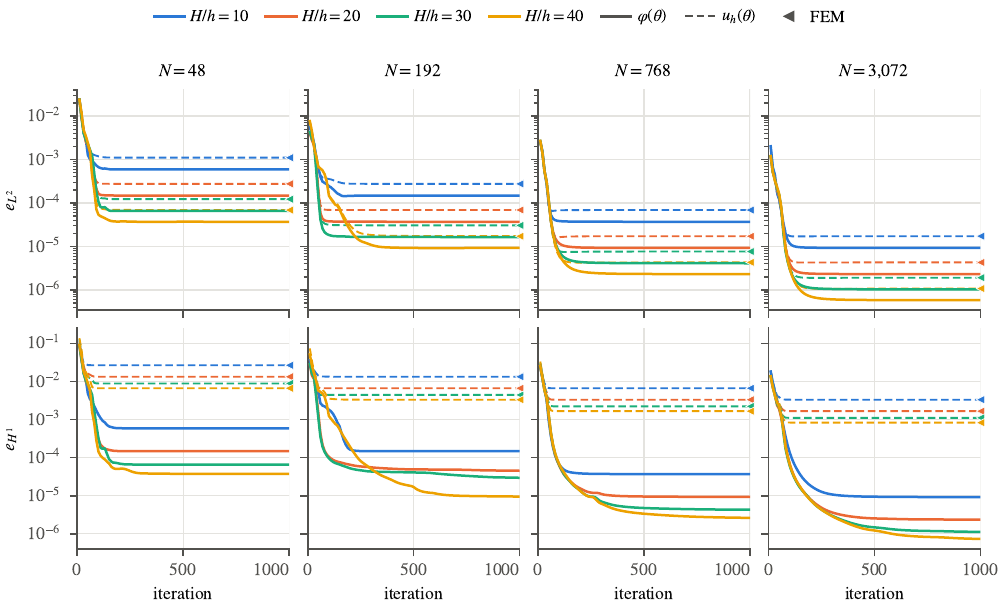}
\caption{Errors of $\varphi (\theta)$ (solid) and $u_{h} (\theta)$ (dashed) against the outer iteration of Algorithm~\ref{alg:dgn} for the runs of Figure~\ref{fig:poisson-single-h}, one colour per $H / h$. The triangles on the right edge mark the errors of the \ac{FEM} solution.}
\label{fig:poisson-single-gn}
\end{figure}

Figure~\ref{fig:poisson-single-gn} shows the convergence history of Algorithm~\ref{alg:dgn} for the same runs. The
errors of $u_{h} (\theta)$ reach those of the \ac{FEM} solution within 50 to 330 outer
iterations. The $H^{1}$ error of $\varphi (\theta)$ needs more iterations as the mesh is refined,
and on the finer meshes it is still decreasing after 1000 iterations.

\subsubsection{Multi-frequency solutions}\label{sec:exp-poisson-multi}
\begin{figure}[tbp]
\centering
\includegraphics[width=\textwidth]{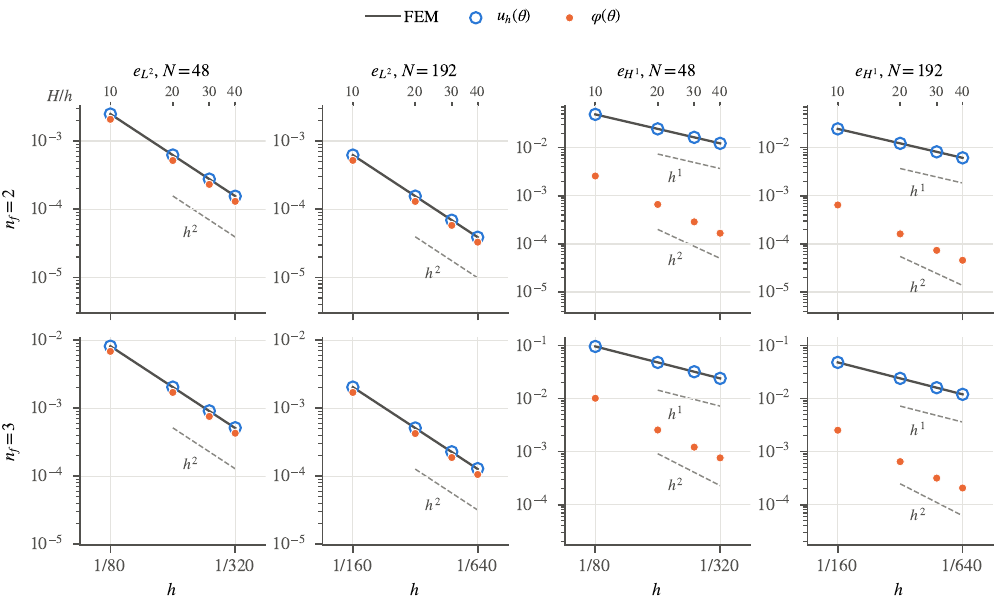}
\caption{As Figure~\ref{fig:poisson-single-h}, for the multi-frequency solutions \eqref{eq:exp-poisson-multi} with $n_{f} = 2 , 3$ (rows): $L^{2}$ errors in the two left columns and $H^{1}$ errors in the two right ones.}
\label{fig:poisson-multi-h}
\end{figure}

\begin{figure}[tbp]
\centering
\includegraphics[width=\textwidth]{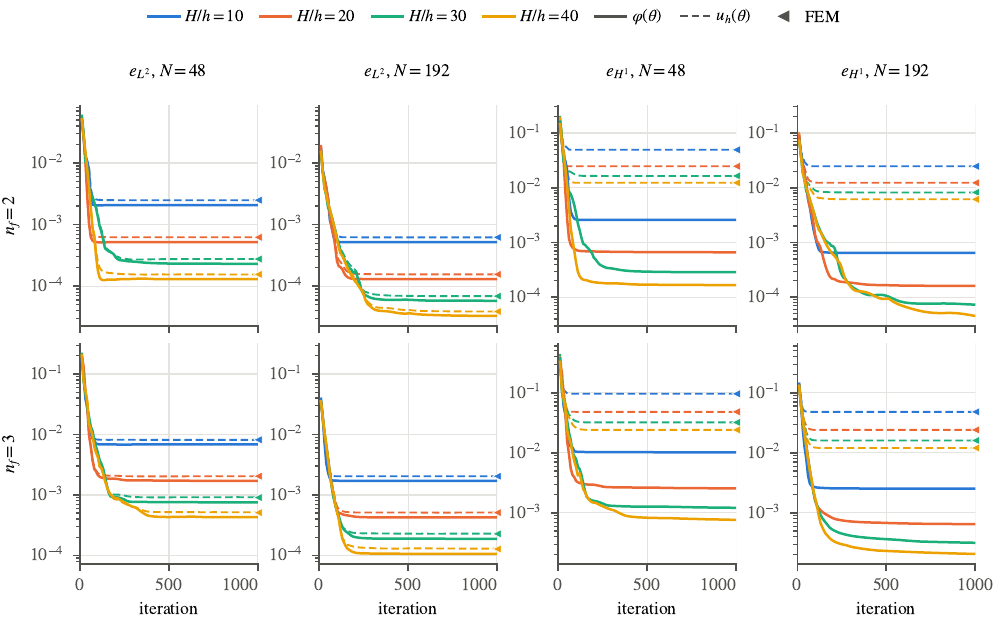}
\caption{As Figure~\ref{fig:poisson-single-gn}, for the runs of Figure~\ref{fig:poisson-multi-h}, with the same layout.}
\label{fig:poisson-multi-gn}
\end{figure}

For the multi-frequency solutions \eqref{eq:exp-poisson-multi} we consider $N = 48$ and
$N = 192$, with the same values of $H / h$, $\delta / H = 1 / 5$ and the same local networks
as above. For $n_{f} = 2$ and $n_{f} = 3$, Figure~\ref{fig:poisson-multi-h} and Figure~\ref{fig:poisson-multi-gn} show
the same behaviour as for the single-frequency solution: $u_{h} (\theta)$ matches the \ac{FEM}
solution, the $L^{2}$ error of $\varphi (\theta)$ is about 0.84 times that of the \ac{FEM} solution, and
its $H^{1}$ error is between 9.5 and 135 times smaller. As the number of frequencies grows,
the gap with the \ac{FEM} solution in $H^{1}$ narrows, and more iterations are needed on the
finer meshes.

\begin{figure}[tbp]
\centering
\includegraphics[width=\textwidth]{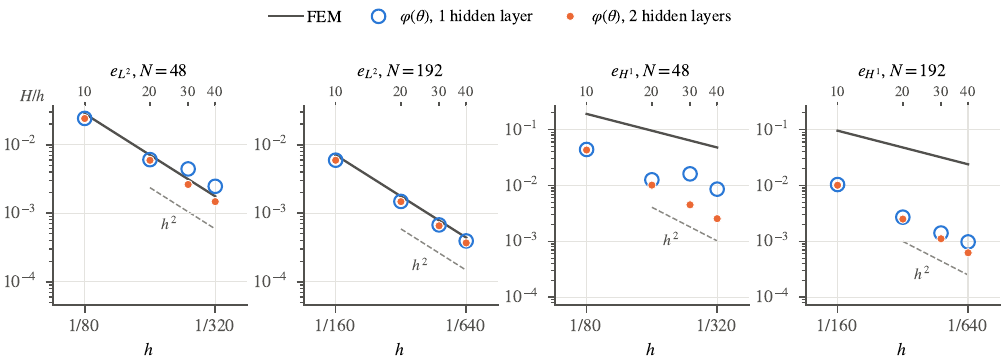}
\caption{As Figure~\ref{fig:poisson-multi-h}, for $n_{f} = 4$: errors of the \ac{FEM} solution and of $\varphi (\theta)$ with local networks with 1 and 2 hidden layers of 10 neurons.}
\label{fig:poisson-multi4-depth-h}
\end{figure}

\begin{figure}[tbp]
\centering
\includegraphics[width=\textwidth]{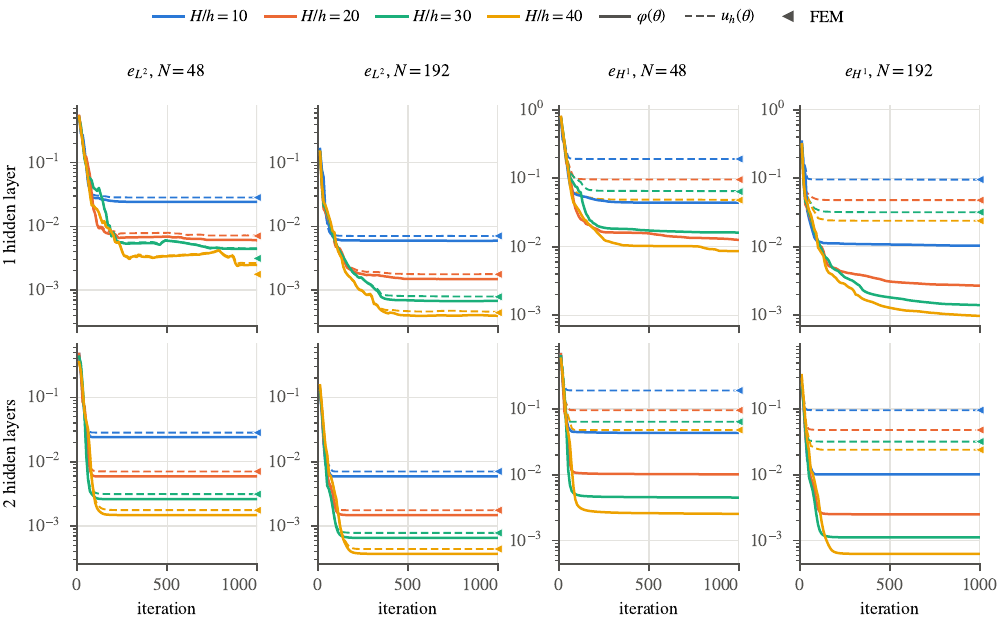}
\caption{As Figure~\ref{fig:poisson-multi-gn}, for $n_{f} = 4$ with local networks with 1 (top) and 2 (bottom) hidden layers of 10 neurons.}
\label{fig:poisson-multi4-depth-gn}
\end{figure}

For $n_{f} = 4$, whose highest frequency is $16 \pi$ in each direction, one hidden layer is
no longer enough. Figure~\ref{fig:poisson-multi4-depth-h} and Figure~\ref{fig:poisson-multi4-depth-gn} compare
local networks with one and two hidden layers of 10 neurons, that is, $m_{i} = 41$ and
$m_{i} = 151$ parameters. With one hidden layer, $\varphi (\theta)$ loses the $h^{2}$ convergence.
Two hidden layers restore it in both norms, and Algorithm~\ref{alg:dgn} converges faster. Three
hidden layers ($m_{i} = 261$) bring no further improvement, and we do not report them.

\subsubsection{Convergence of the PCG method}\label{sec:exp-poisson-pcg}
We now assess the effect of the coarse correction on the inner solver of step 7 of
Algorithm~\ref{alg:dgn}, comparing the two-level preconditioner $B^{\mathrm{mul}}$ of \eqref{eq:Bmul}, used so far,
with the one-level additive Schwarz preconditioner $B_{\mathrm{bl}}$ of \eqref{eq:Bbl}, for which the
conjugate gradient method starts from zero. These experiments, and those of
Section~\ref{sec:exp-poisson-time}, use a separate set of runs with 100 outer iterations, the values of
$N$ and $H / h$ of Section~\ref{sec:exp-poisson-single}, both overlaps $\delta / H = 1 / 5$ and
$\delta / H = 2 / 5$, and the solution $u^{*} (x) = \sin (2 \pi x_{1}) \sin (2 \pi x_{2})$.

\begin{figure}[tbp]
\centering
\includegraphics[width=\textwidth]{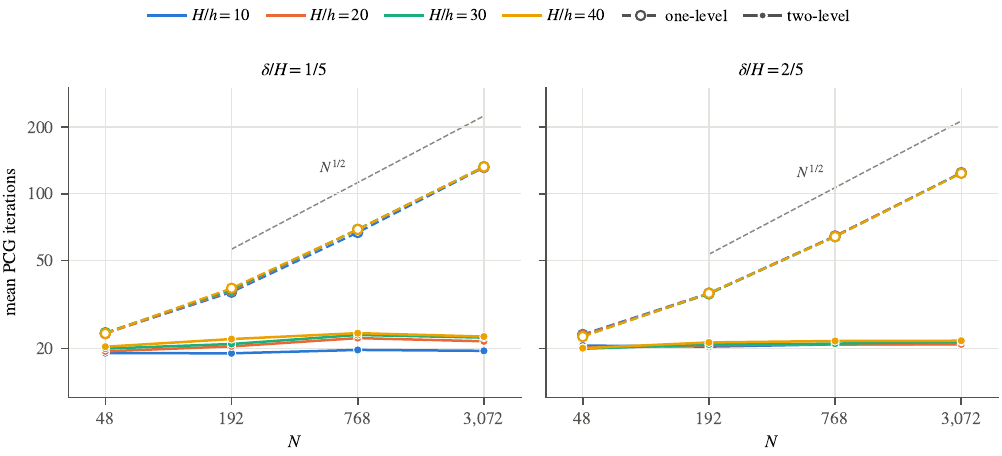}
\caption{Mean number of \ac{PCG} iterations per outer iteration of Algorithm~\ref{alg:dgn}, over the first 100 outer iterations, against the number of subdomains $N$, for the solution $u^{*} (x) = \sin (2 \pi x_{1}) \sin (2 \pi x_{2})$ and overlaps $\delta / H = 1 / 5$ (left) and $\delta / H = 2 / 5$ (right). Each colour corresponds to a value of $H / h$. Dashed lines with open markers: one-level preconditioner $B_{\mathrm{bl}}$ of \eqref{eq:Bbl}; solid lines with filled markers: two-level preconditioner $B^{\mathrm{mul}}$ of \eqref{eq:Bmul}.}
\label{fig:poisson-single-pcg}
\end{figure}

Figure~\ref{fig:poisson-single-pcg} shows the mean number of \ac{PCG} iterations per outer iteration
against $N$. With the one-level preconditioner it grows with $N$, from about 23 for
$N = 48$ to about 130 for $N = 3072$, approaching the rate $N^{1 / 2}$ expected for
one-level Schwarz preconditioners \cite[Section 1.3]{Toselli2005}. With the two-level
preconditioner it stays at about 20, between 19 and 23.5, for all values of $N$, $H / h$ and
$\delta / H$, as predicted by the bound \eqref{eq:dn-kappa}, which does not depend on $N$. It is
also robust to the depth of the local networks: for $n_{f} = 4$ with 1, 2 and 3 hidden
layers it stays between 19 and 25, see Table~\ref{tab:poisson-multi4-depth-pcg}.

\begin{table}[tbp]
\caption{Mean number of \ac{PCG} iterations per outer iteration with the two-level preconditioner, over all the outer iterations of each run, for $n_{f} = 4$, $\delta / H = 1 / 5$ and local networks with 1, 2 and 3 hidden layers of 10 neurons.}
\label{tab:poisson-multi4-depth-pcg}
\centering
\input{sections/table_poisson-multi4-depth-pcg.tex}
\end{table}

\subsubsection{Weak scalability and breakdown of the computing time}\label{sec:exp-poisson-time}
We assess the weak scalability of the wall-clock time of Algorithm~\ref{alg:dgn}, with the runs
of Section~\ref{sec:exp-poisson-pcg}, each repeated five times. Each timed stage of the outer
iteration is preceded by an untimed barrier, its time is the maximum over the processes,
and for each stage we report the minimum of this time over the five repetitions.

\begin{figure}[tbp]
\centering
\includegraphics[width=\textwidth]{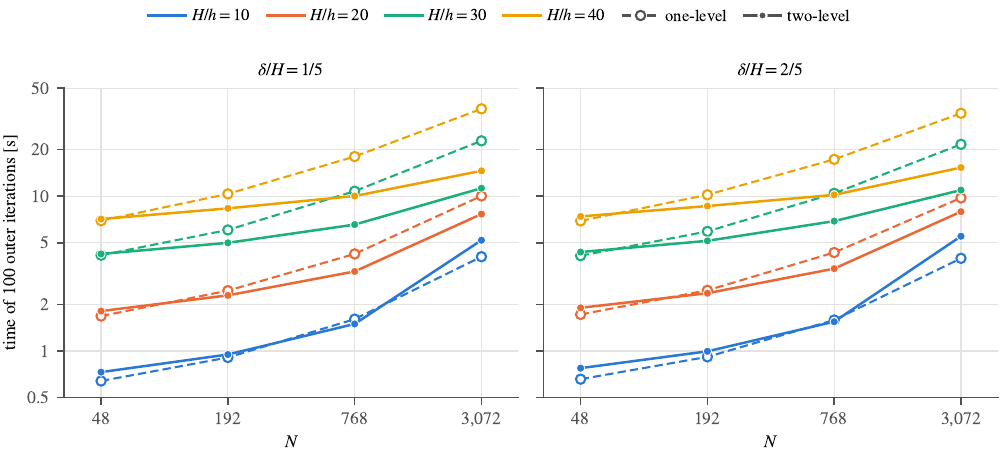}
\caption{As Figure~\ref{fig:poisson-single-pcg}, for the wall-clock time of the 100 outer iterations, with one process per subdomain: minimum over five repetitions of the maximum over the processes.}
\label{fig:poisson-single-time}
\end{figure}

Figure~\ref{fig:poisson-single-time} shows the time of the 100 outer iterations against $N$. With the
two-level preconditioner and a fixed $H / h$, the time grows from $N = 48$ to $N = 3072$
by a factor of about 2 for $H / h = 40$ and of about 7 for $H / h = 10$: larger subdomains
hide the cost of the coarse solve and of the global communication better. With the
one-level preconditioner it grows by a factor of 5 to 6.5 for every $H / h$, following the
number of \ac{PCG} iterations. For $N = 3072$ the two-level preconditioner is up to 2.5 times
faster than the one-level one, for $H / h = 40$, while for $H / h = 10$ the coarse level does
not pay off.

\begin{figure}[tbp]
\centering
\includegraphics[width=\textwidth]{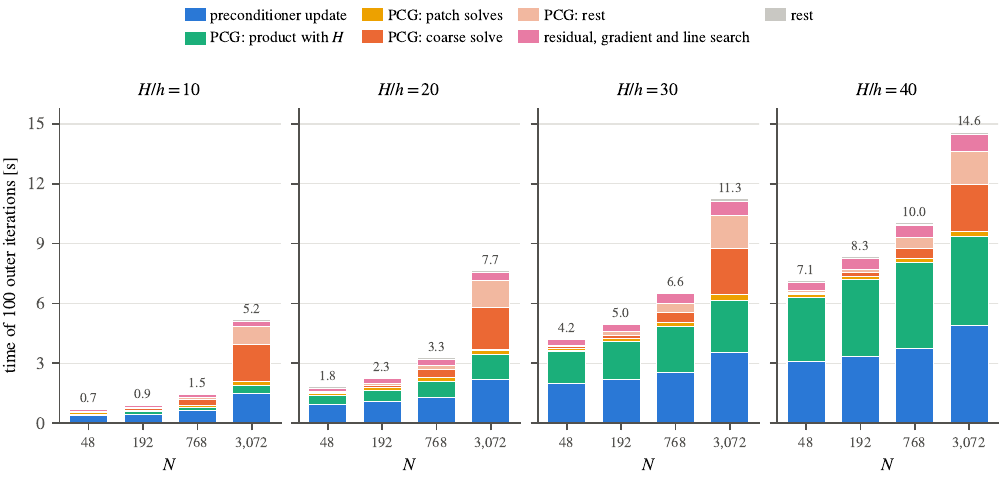}
\caption{Breakdown into stages of the times of Figure~\ref{fig:poisson-single-time} for the two-level preconditioner and $\delta / H = 1 / 5$, one panel per $H / h$, with the total on top of each bar. The \ac{PCG} solve is split into the products with $H_{\theta}^{\lambda}$, the patch solves of $B_{\mathrm{bl}}$, the coarse solve and the rest, mostly inner products and vector updates. The residual and gradient are steps 1--2 of Algorithm~\ref{alg:dgn}, except for the local Jacobians $\mathrm{d}\varphi_{\theta^{i}}$, which are computed in the update of the preconditioner. The rest of the outer iteration includes barriers, garbage collection and bookkeeping.}
\label{fig:poisson-single-time-breakdown}
\end{figure}

Figure~\ref{fig:poisson-single-time-breakdown} breaks down the time with the two-level preconditioner
and $\delta / H = 1 / 5$ into the stages of the outer iteration. Up to $N = 768$ the local
work dominates: the update of the preconditioner, which computes the local Jacobians
$\mathrm{d}\varphi_{\theta^{i}}$ and factorises the patch blocks, and the products with $H_{\theta}^{\lambda}$. From
$N = 768$ to $N = 3072$ the time grows mainly because of the coarse solve, which every
process repeats redundantly, and of the global reductions. Solving the coarse problem on a
subset of the processes, or adding a further level, would reduce this overhead.

\begin{figure}[tbp]
\centering
\includegraphics[width=\textwidth]{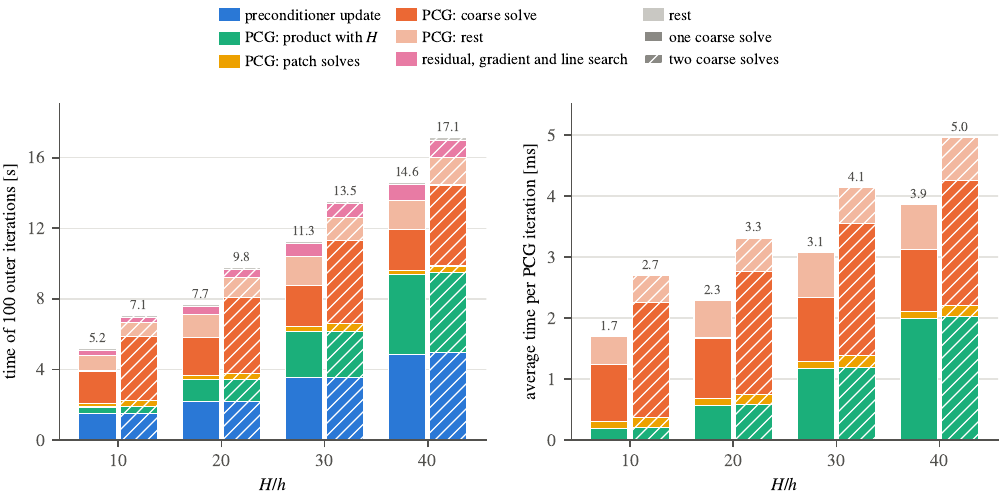}
\caption{Effect of the initial coarse correction of the \ac{PCG} iterate, for $N = 3072$ and $\delta / H = 1 / 5$. Plain bars: with the correction, one coarse solve per application of $B^{\mathrm{mul}}$; hatched bars: without it, two. Left: stages of the 100 outer iterations as in Figure~\ref{fig:poisson-single-time-breakdown}. Right: average time per \ac{PCG} iteration, the time of the \ac{PCG} solves divided by their total number of iterations, split as the \ac{PCG} solve in Figure~\ref{fig:poisson-single-time-breakdown}.}
\label{fig:poisson-single-time-coarse-correction}
\end{figure}

We also repeated the runs with $N = 3072$ and $\delta / H = 1 / 5$ without the initial
coarse correction of the \ac{PCG} iterate, step 6 of Algorithm~\ref{alg:dgn}. Both variants give the same
iterates in exact arithmetic, but with the correction each application of $B^{\mathrm{mul}}$ needs
one coarse solve instead of two, see Remark~\ref{rem:one-solve}. As shown in
Figure~\ref{fig:poisson-single-time-coarse-correction}, this reduces the time per \ac{PCG} iteration by 22\%
to 37\%, and the time of the 100 outer iterations by 15\% to 26\%, the saving being largest
for the smallest subdomains, $H / h = 10$.

\subsubsection{Comparison against BFGS and SSBroyden}\label{sec:exp-poisson-qn}
We compare Algorithm~\ref{alg:dgn} with two quasi-Newton methods commonly used to train neural
network approximations of \acp{PDE}, \ac{BFGS} \cite[Chapter 6]{Nocedal2006}
and the \acf{SSBroyden} method of \cite{Urban2025,Kiyani2025}, with the
implementations of Optim.jl \cite{Mogensen2018} and the line search of \cite{HagerZhang2005}. They are
applied to the same distributed network, loss and initial parameters as Algorithm~\ref{alg:dgn}, store a
dense approximation of the inverse of the Hessian, of size $m \times m$, distributed with
ScaLAPACK, and are not preconditioned. We consider $n_{f} = 4$, local networks with 1 and 2
hidden layers, $N = 48$ and $N = 192$, $H / h \in \{10 , 20 , 30 , 40\}$ and $\delta / H = 1 / 5$,
with 5000 quasi-Newton iterations against 1000 of Algorithm~\ref{alg:dgn}.

\begin{figure}[tbp]
\centering
\includegraphics[width=\textwidth]{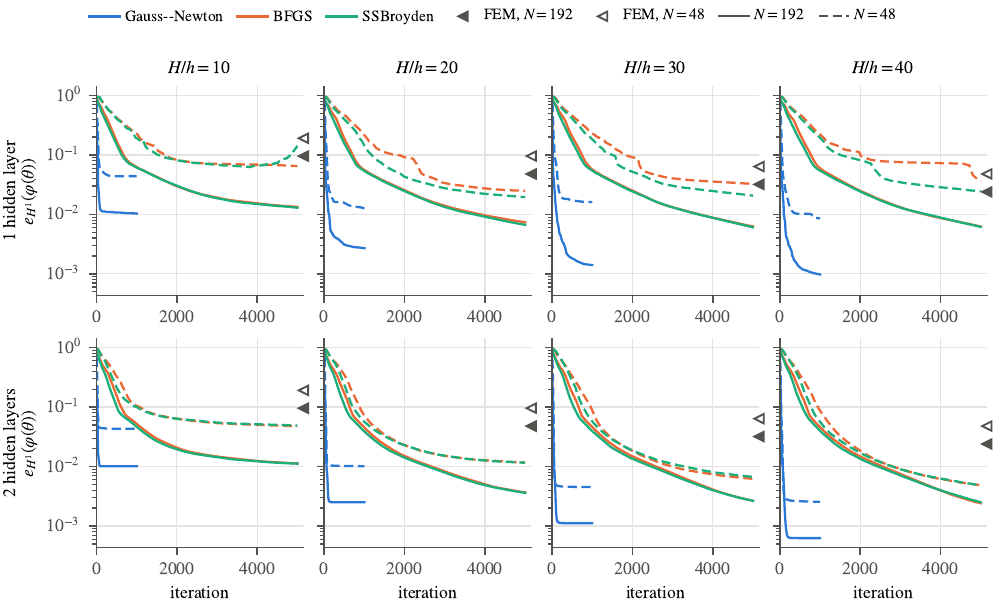}
\caption{$H^{1}$ error of $\varphi (\theta)$ against the iteration for Algorithm~\ref{alg:dgn}, \ac{BFGS} and \ac{SSBroyden}, for $n_{f} = 4$ and $\delta / H = 1 / 5$, with local networks with 1 (top) and 2 (bottom) hidden layers, one column per $H / h$. Solid lines: $N = 192$; dashed lines: $N = 48$. Triangles on the right edge: $H^{1}$ error of the \ac{FEM} solution, filled for $N = 192$ and open for $N = 48$.}
\label{fig:poisson-multi4-optimizers-iterations}
\end{figure}

\begin{figure}[tbp]
\centering
\includegraphics[width=\textwidth]{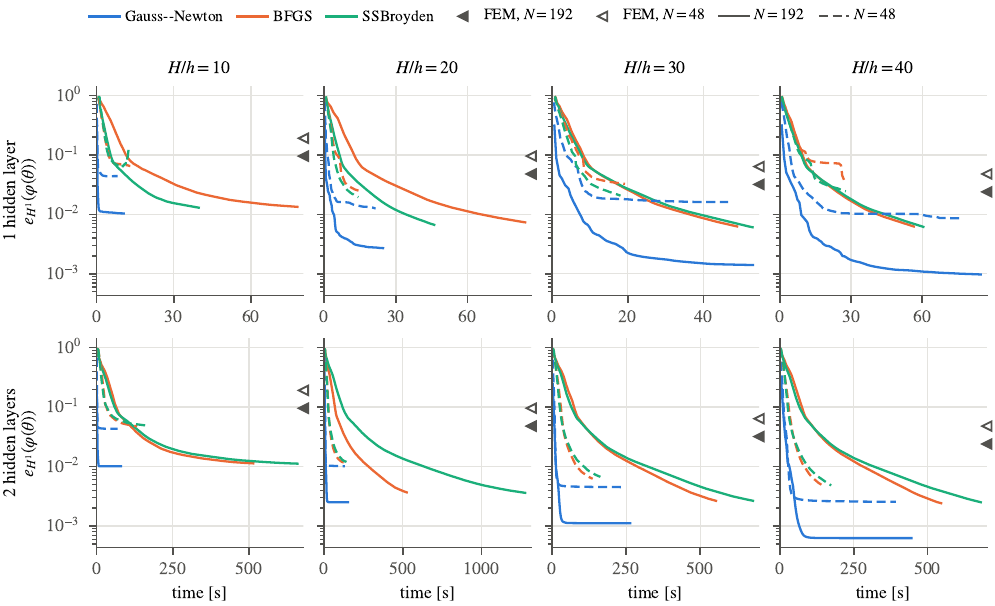}
\caption{As Figure~\ref{fig:poisson-multi4-optimizers-iterations}, against the wall-clock time of the optimisation.}
\label{fig:poisson-multi4-optimizers-time}
\end{figure}

Per iteration, Algorithm~\ref{alg:dgn} reduces the errors much faster than both quasi-Newton methods, see
Figure~\ref{fig:poisson-multi4-optimizers-iterations}. Although each of its iterations is more
expensive, it reaches the final $H^{1}$ error of the better quasi-Newton method faster in all
16 cases, by factors between 1.7 and 79, see Figure~\ref{fig:poisson-multi4-optimizers-time}. The
advantage grows with $N$ and with the depth of the networks, since the memory and the cost
per iteration of the quasi-Newton methods grow as $m^{2}$, that is, as $N^{2}$ in a weak
scaling setting.

\subsection{Convection--diffusion--reaction problem}\label{sec:exp-cdr}
\subsubsection{Problem definition}\label{sec:exp-cdr-def}
We consider the convection--diffusion--reaction problem of \cite[Section 5.1.5]{Bioli2026} on
the unit square $\Omega = (0 , 1)^{2}$, with mixed boundary conditions: find $u^{*}$ such that
\begin{equation}\label{eq:exp-cdr}
- \nabla \cdot (\nu \nabla u^{*}) + \mathbf{b} \cdot \nabla u^{*} + c u^{*} = f \text{ in } \Omega , \quad u^{*} = u_{D} \text{ on } \Gamma_{D} , \quad \nu \nabla u^{*} \cdot \mathbf{n} = t \text{ on } \Gamma_{N} ,
\end{equation}
where $\mathbf{n}$ is the outward unit normal, the Dirichlet boundary $\Gamma_{D}$ is the union
of the left and right sides of $\Omega$, $x_{1} \in \{0 , 1\}$, and the Neumann boundary
$\Gamma_{N}$ is the union of the bottom and top sides, $x_{2} \in \{0 , 1\}$. The diffusion
coefficient, the convection field and the reaction coefficient are
\begin{equation}\label{eq:exp-cdr-coeffs}
\nu (x) = 2 + \sin (x_{1} + 2 x_{2}) , \quad \mathbf{b} (x) = (\sqrt{x_{1} - x_{2}^{2} + 5} , \, \sqrt{x_{2} - x_{1}^{2} + 5}) , \quad c (x) = e^{x_{1} / 2 - x_{2} / 3} + 2 ,
\end{equation}
so that $1 \le \nu \le 3$, $c \ge 2 + e^{- 1 / 3}$, and the arguments of the square roots
are at least 4 in $\overline{\Omega}$. The source term $f$, the Dirichlet data $u_{D}$ and the
Neumann data $t$ are computed from the exact solution
\begin{equation}\label{eq:exp-cdr-exact}
u^{*} (x) = \sin (3.2 x_{1} (x_{1} - x_{2})) \cos (4.3 x_{2} + x_{1}) + \sin (4.6 (x_{1} + 2 x_{2})) \cos (2.6 (x_{2} - 2 x_{1})) .
\end{equation}

In the setting of Section~\ref{sec:setting}, $U = H^{1}_{0 , \Gamma_{D}} (\Omega)$, the subspace of
$H^{1} (\Omega)$ of functions with zero trace on $\Gamma_{D}$, and
\begin{equation}\label{eq:exp-cdr-forms}
a (u , v) = \int_{\Omega} \nu \nabla u \cdot \nabla v + (\mathbf{b} \cdot \nabla u) v + c u v , \quad \ell (v) = \int_{\Omega} f v + \int_{\Gamma_{N}} t v ,
\end{equation}
with the Dirichlet data imposed through the lifting $\overline{u}_{h}$ of Section~\ref{sec:fe}. Because of
the convection term the form $a$ is not symmetric, and the Ritz energy is not available.
We take the Dirichlet inner product $(u, v)_{U} = \int_{\Omega} \nabla u \cdot \nabla v$
on $U$, as in \cite{Bioli2026}, and the loss is half the squared dual norm of the residual
\eqref{eq:f}. On $U_{h}$ it is the discrete dual norm of \eqref{eq:dual-discrete},
\begin{equation}\label{eq:exp-cdr-loss}
\mathcal{L} (\theta) = \frac{1}{2} r (\theta)^{T} M^{- 1} r (\theta) , \quad r (\theta) = A u (\theta) - b ,
\end{equation}
with $A$ and $b$ the stiffness matrix and the load vector of \eqref{eq:matrices} for the forms
\eqref{eq:exp-cdr-forms}, and $M$ the stiffness matrix of the Laplacian on $U_{h}$, the Gram matrix
of the Dirichlet inner product. Each evaluation of \eqref{eq:exp-cdr-loss}, and of its
derivatives, thus requires the action of $M^{- 1}$, which is computed with MUMPS as described
above.

The loss \eqref{eq:exp-cdr-loss} and its gradient $\mathrm{d} \mathcal{L}_{\theta} = D^{T} A^{T} M^{- 1} r$ of
\eqref{eq:discrete-gn} are evaluated exactly, but in the Gauss--Newton form we replace the form
$g$ of \eqref{eq:g}, whose matrix on $U_{h}$ is $A^{T} M^{- 1} A$, by the symmetric positive definite
form
\begin{equation}\label{eq:exp-cdr-metric}
\tilde{g} (v , w) := \int_{\Omega} \nu \nabla v \cdot \nabla w ,
\end{equation}
the diffusion part of $a$, with matrix $K_{\nu}$, so that the Gauss--Newton form becomes
$\tilde{H}_{\theta} = D^{T} K_{\nu} D$. The replacement preserves the equivalence with the norm
of $U$. By \eqref{eq:g-equiv}, $\beta_{0}^{2} \lVert v \rVert_{U}^{2} \le g (v , v) \le \gamma^{2} \lVert v \rVert_{U}^{2}$,
and since $1 \le \nu \le 3$, $\lVert v \rVert_{U}^{2} \le \tilde{g} (v , v) \le 3 \lVert v \rVert_{U}^{2}$, so
\begin{equation*}
\frac{\beta_{0}^{2}}{3} \, \tilde{g} (v , v) \le g (v , v) \le \gamma^{2} \, \tilde{g} (v , v) \quad \forall v \in U ,
\end{equation*}
and $\tilde{g}$ is spectrally equivalent to $g$ with constants of the problem. The same replacement is made in the preconditioner of
Section~\ref{sec:dn-algorithm}. The replacement changes the method. The step is no longer
the Gauss--Newton step of Section~\ref{sec:newton}, but it is a descent direction, the Gauss--Newton
step up to the equivalence constants $\beta_{0}^{2} / 3$ and $\gamma^{2}$, and the analysis of
Section~\ref{sec:deflation} and Section~\ref{sec:distributed}, including the bound of Theorem~\ref{thm:dn-kappa}, applies to
$\tilde{H}_{\theta}$ since $\tilde{g}$ is symmetric, coercive and local, see Remark~\ref{rem:metric}. A product with $\tilde{H}_{\theta}$ then needs no solve with $M$, so that
$M^{- 1}$ is applied only to evaluate the loss and its gradient. In \cite{Bioli2026} the
corresponding approximation uses the Dirichlet inner product
$\int_{\Omega} \nabla v \cdot \nabla w$, without $\nu$. Including $\nu$, so that
$\tilde{g}$ contains the principal part of the operator, accelerates the
convergence of Algorithm~\ref{alg:dgn}, with losses up to 280 times smaller after 100 iterations, and we
report only results with $\tilde{g}$.

The meshes, finite element spaces and partitions into subdomains are those of the Poisson
problem in Section~\ref{sec:exp-poisson-def}, with $k = 1$ and the overlap $\delta = H / 5$.

\subsubsection{Convergence}\label{sec:exp-cdr-conv}
\begin{figure}[tbp]
\centering
\includegraphics[width=\textwidth]{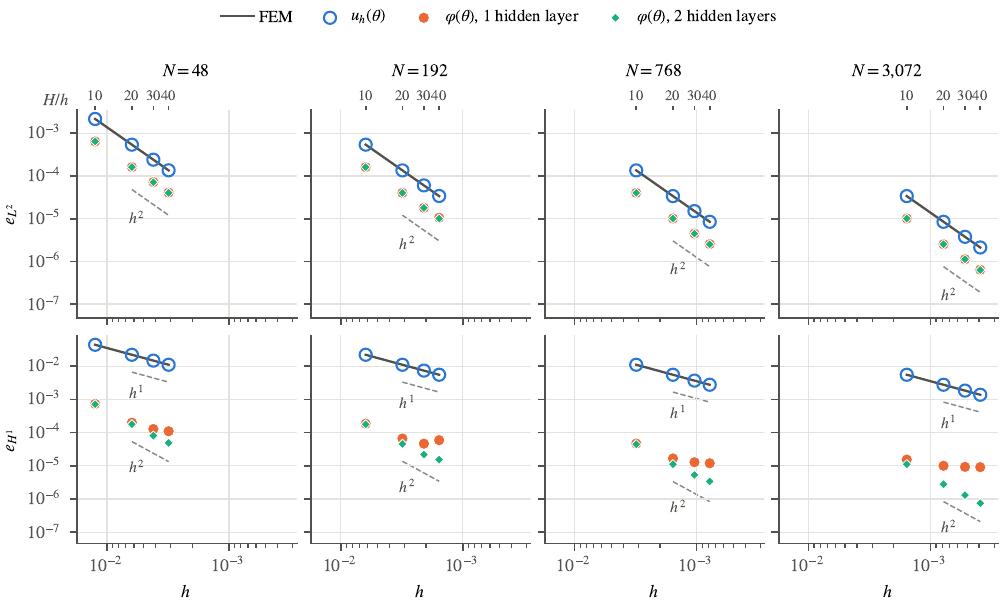}
\caption{Relative $L^{2}$ (top) and $H^{1}$ (bottom) errors of the \ac{FEM} solution, of $u_{h} (\theta)$ and of $\varphi (\theta)$ against $h$, for the convection--diffusion--reaction problem \eqref{eq:exp-cdr}. Each column has a fixed number of subdomains $N$, with $H / h$ given on top. All panels share the same $h$ axis. The diamonds are the errors of $\varphi (\theta)$ with local networks with two hidden layers instead of one; the errors of $u_{h} (\theta)$ are those with one hidden layer.}
\label{fig:cdr-h}
\end{figure}

Figure~\ref{fig:cdr-h} shows the errors after 1000 outer iterations against $h$, as in
Figure~\ref{fig:poisson-single-h}, with local networks with one hidden layer (circles) and, as for
$n_{f} = 4$ in Section~\ref{sec:exp-poisson-multi}, with two hidden layers of 10 neurons (diamonds,
$m_{i} = 151$). As for the Poisson problem, $u_{h} (\theta)$ matches the \ac{FEM} solution, to within
0.6\% in $L^{2}$, and $\varphi (\theta)$ is more accurate than it. With both depths, the $L^{2}$ error
of $\varphi (\theta)$ is about 0.3 times that of the \ac{FEM} solution and converges as $h^{2}$. With one
hidden layer, however, the convergence of its $H^{1}$ error flattens on the finer meshes,
down to a rate of 0.07 between the two finest meshes for $N = 3072$. With two hidden
layers its $H^{1}$ error is between 60 and 1800 times smaller than that of the \ac{FEM} solution,
and converges with rates of 1.6 to 2.0, except between the two finest meshes for $N = 192$,
where the rate is 1.2.

\begin{figure}[tbp]
\centering
\includegraphics[width=\textwidth]{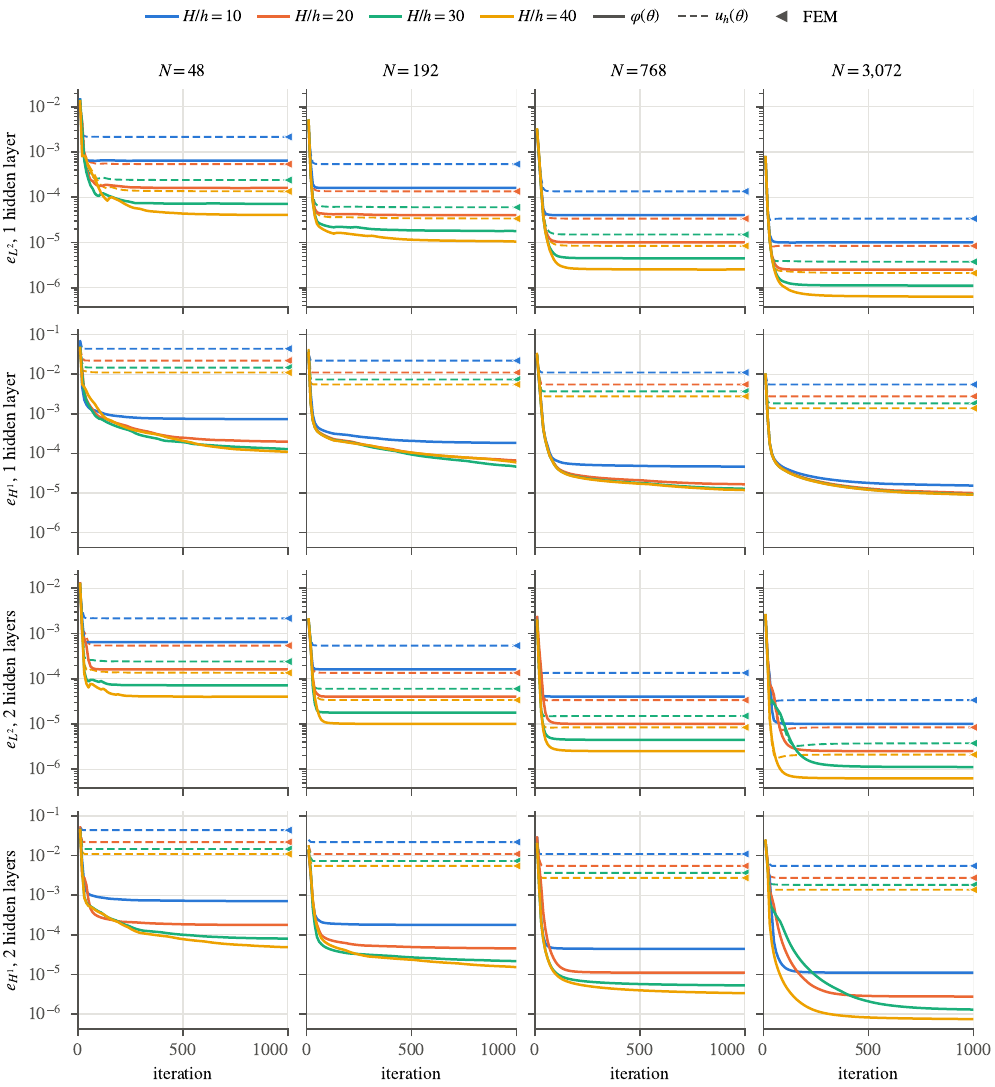}
\caption{Errors of $\varphi (\theta)$ (solid) and $u_{h} (\theta)$ (dashed) against the outer iteration of Algorithm~\ref{alg:dgn} for the runs of Figure~\ref{fig:cdr-h}, one colour per $H / h$, with local networks with one hidden layer (two top rows) and two hidden layers (two bottom rows). The triangles on the right edge mark the errors of the \ac{FEM} solution.}
\label{fig:cdr-gn}
\end{figure}

Figure~\ref{fig:cdr-gn} shows the convergence history of Algorithm~\ref{alg:dgn} for the same runs. With both depths,
the errors of $u_{h} (\theta)$ reach those of the \ac{FEM} solution within 20 to 340 outer
iterations. With one hidden layer, the $H^{1}$ error of $\varphi (\theta)$ is still decreasing after
1000 iterations on the finer meshes, while with two hidden layers it reaches lower values in
fewer iterations. The flattening observed with one hidden layer is thus due both to the
fixed budget of 1000 iterations and to the local networks.

\subsubsection{Weak scalability and breakdown of the computing time}\label{sec:exp-cdr-time}
\begin{figure}[tbp]
\centering
\includegraphics[width=\textwidth]{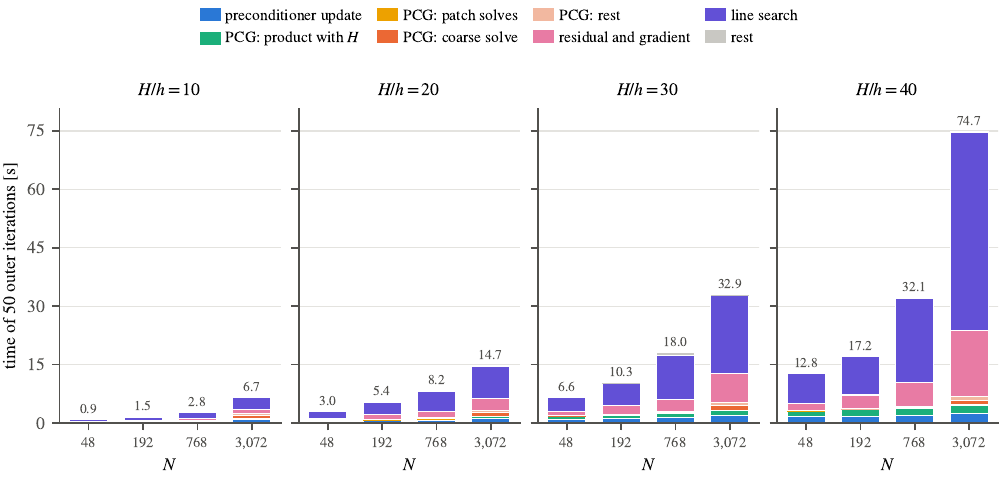}
\caption{Breakdown into stages of the wall-clock time of 50 outer iterations of Algorithm~\ref{alg:dgn} for the convection--diffusion--reaction problem, with one process per subdomain, one panel per $H / h$, with the total on top of each bar: minimum over five repetitions of the maximum over the processes. The stages are as in Figure~\ref{fig:poisson-single-time-breakdown}, with the line search shown separately from the residual and gradient.}
\label{fig:cdr-time-breakdown}
\end{figure}

We assess the weak scalability of the wall-clock time of Algorithm~\ref{alg:dgn} for the
convection--diffusion--reaction problem as in Section~\ref{sec:exp-poisson-time}, for the runs of
Figure~\ref{fig:cdr-h} with one hidden layer, restricted to 50 outer iterations.
Figure~\ref{fig:cdr-time-breakdown} breaks down their time into the stages of
Figure~\ref{fig:poisson-single-time-breakdown}, with the line search shown separately from the
residual and the gradient, steps 1--2 of Algorithm~\ref{alg:dgn}. The bottleneck is the evaluation of the
discrete dual norm. Every evaluation of the loss \eqref{eq:exp-cdr-loss} and of its gradient
requires a solve with $M$, and the residual, the gradient and the line search take between
63\% and 91\% of the time. Their cost grows by a factor of 5 to 7 from $N = 48$ to
$N = 3072$, a growth we attribute to the solves with $M$, done by MUMPS on $N / 48$
processes. The solution of the Gauss--Newton systems, instead, behaves as for the Poisson
problem: the number of \ac{PCG} iterations per outer iteration is between 18 and 21, nearly
independent of $N$ and $H / h$. Replacing the direct solves with $M$ by a scalable solver,
such as a conjugate gradient method preconditioned with algebraic multigrid, and reducing
the number of loss evaluations in the line search would reduce this cost.

%% file: sections/table_poisson-multi4-depth-pcg.tex
\begin{tabular}{crrrrr}
\toprule
\multirow{2}{*}{hidden layers} & \multirow{2}{*}{$N$} & \multicolumn{4}{c}{$H/h$} \\
\cmidrule(lr){3-6}
 & & 10 & 20 & 30 & 40 \\
\midrule
\multirow{2}{*}{1} & 48 & 20.0 & 20.6 & 20.6 & 21.0 \\
 & 192 & 19.1 & 20.8 & 20.9 & 21.6 \\
\multirow{2}{*}{2} & 48 & 21.3 & 21.6 & 21.8 & 21.7 \\
 & 192 & 21.2 & 22.6 & 23.0 & 24.5 \\
\multirow{2}{*}{3} & 48 & 19.5 & 22.4 & 21.8 & 22.8 \\
 & 192 & 21.0 & 23.3 & 24.0 & 24.3 \\
\bottomrule
\end{tabular}

%% file: sections/06_conclusions.tex
\section{Conclusions}\label{sec:conclusions}
We have formulated the Gauss--Newton method for the squared dual norm of the residual of
a \ac{PDE} at the function space level, for an arbitrary parametrisation
map. The Gauss--Newton form is the pullback of the metric induced by the dual norm, and
its conditioning separates into a part fixed by the problem and a part due to the
parametrisation. We have preconditioned it with a two-level preconditioner whose coarse
space is a fixed subspace of the solution space, through its preimage orthogonal to the
kernel of the differential, with conditions under which
the computed step has no kernel component. For the distributed network, a sum of local
networks weighted by a partition of unity with cores, the kernel splits along the
networks, the partition of unity lies in the tangent space at every point with a preimage
computed inside each network, and the two-level preconditioner built from patches of
networks and this coarse space has a condition number bounded independently of the
number of networks, up to two constants of the local tangent spaces. With finite element
interpolation the method needs no linear solve in the energy case and communicates only
between neighbours and through a coarse problem of the size of the number of networks. In
the numerical experiments, the Poisson problem with local networks of one hidden
layer, 125,952 parameters in total, interpolated onto a finite element mesh with 4.9
million degrees of freedom for the loss, is solved on 3072 processes at a cost of 0.15 s
per Gauss--Newton iteration, with about 20 \ac{PCG} iterations
per Gauss--Newton iteration independently of the number of networks. The largest problem
solved, the convection--diffusion--reaction problem on the same mesh with local networks
of two hidden layers, has 463,872 parameters. The distributed network is more accurate than the finite element solution on the
same mesh: its $L^{2}$ error levels off after about 300 iterations at about half that of the
finite element solution, and its $H^{1}$ error nearly levels off after about 800 iterations,
about 1000 times smaller than that of the finite element solution.

The constants $C_{\mathrm{ext}} (\theta)$ and $C_{t} (\theta)$ of Theorem~\ref{thm:dn-kappa} can be large in
practice, and removing them is future work. An adaptive coarse space in the spirit of
\cite{Spillane2014} reduces the first. For each network the generalised eigenproblem on
$X_{\theta^{i}}$ that compares the energy of $\mathrm{d}\varphi_{\theta^{i}} v$ on $\tilde{\Omega}_{i}$ with its energy
on $\omega_{i}$ has the extension ratios as eigenvalues, and adding the images
$w_{i} \mathrm{d}\varphi_{\theta^{i}} v$ of the eigenvectors above a threshold $\mu$ to $V_{0}$, with the
$K_{\theta}$-orthogonal preimages $R_{i}^{T} v$, replaces $C_{\mathrm{ext}} (\theta)$ by $\mu$ in the constant of
\eqref{eq:dn-kappa}. The eigenproblems are local, computed from the local singular value
decompositions at each $\theta$, and the coarse matrix keeps its sparsity. The constant
$C_{t} (\theta)$ is a ratio of sensitivities rather than a direction of poor conditioning,
so it is not reduced by the coarse correction but by a diagonal rescaling of the parameters, the
scaling of \cite{Marquardt1963}, that is, a diagonal inner product in place of the Euclidean one
in the damping.

Other directions concern the realisation of the method at scale. The coarse problem,
gathered and factorised redundantly on every process, dominates the growth of the
computing time with the number of networks for the largest values of $N$; solving it on a
subset of the processes, or adding a further level, would reduce this overhead. Beyond
the energy case, as for the convection--diffusion--reaction problem, the solves with $M$
needed to evaluate the discrete dual norm and its gradient dominate the computing time.
Replacing them by one cycle of algebraic multigrid, as discussed in Section~\ref{sec:fe}, would remove
this bottleneck. In addition, preconditioners for the Gauss--Newton matrix
$D^{T} A^{T} M^{- 1} A D$ itself, rather than for the spectrally equivalent form $\tilde{g}$ used
in Section~\ref{sec:exp-cdr}, remain to be developed.

%% file: sections/appendix_regularity.tex
\appendix
\section{Regularity of the parametrisation map}\label{app:regularity}

Let $\Omega \subset \mathbb{R}^{d}$ be bounded, let $\mathcal{N} : \mathbb{R}^{d} \times \mathcal{P} \to \mathbb{R}$ be a fully connected
network with activation function $\rho \in C^{k + 1} (\mathbb{R})$, $k \ge 1$, and let
$\iota : C^{1} (\overline{\Omega}) \to U$ be a bounded linear map. Then
$\varphi (\theta) := \iota \mathcal{N} (\cdot ; \theta)$ is a $C^{k}$ map from $\mathcal{P}$ into $U$, with
$\partial_{\theta_{j}} \varphi (\theta) = \iota \, \partial_{\theta_{j}} \mathcal{N} (\cdot ; \theta)$.

\emph{Proof.} The network $\mathcal{N}$ is a composition of affine maps of $(x , \theta)$ and of $\rho$,
applied componentwise. Since $\rho \in C^{k + 1} (\mathbb{R})$, the chain rule gives
$\mathcal{N} \in C^{k + 1} (\mathbb{R}^{d} \times \mathcal{P})$, so $\partial_{\theta}^{\alpha} \partial_{x}^{\beta} \mathcal{N}$ is continuous
for $\lvert \alpha \rvert \le k$ and $\lvert \beta \rvert \le 1$. Let $F (\theta) := (\mathcal{N} , \nabla_{x} \mathcal{N}) (\cdot ; \theta) \in C (\overline{\Omega})^{1 + d}$ and
$G (\theta) := \partial_{\theta} F (\cdot ; \theta)$, with values in the linear maps from $\mathcal{P}$
into $C (\overline{\Omega})^{1 + d}$. Let $\Theta \subset \mathcal{P}$ be compact and convex and let $\theta , \theta + \xi \in \Theta$. For fixed
$x \in \overline{\Omega}$ the function $s \mapsto F (\theta + s \xi) (x)$ is $C^{1}$ on $[0 , 1]$ with
derivative $G (\theta + s \xi) (x) \, \xi$, by the chain rule, since the first derivatives of
$(\mathcal{N} , \nabla_{x} \mathcal{N})$ with respect to $\theta$ are continuous. The fundamental theorem of calculus
gives $F (\theta + \xi) (x) - F (\theta) (x) = \int_{0}^{1} G (\theta + s \xi) (x) \, \xi \mathrm{d} s$, and
subtracting $G (\theta) (x) \, \xi = \int_{0}^{1} G (\theta) (x) \, \xi \mathrm{d} s$,
\begin{equation}\label{eq:app-ftc}
F (\theta + \xi) (x) - F (\theta) (x) - G (\theta) (x) \, \xi = \int_{0}^{1} (G (\theta + s \xi) (x) - G (\theta) (x)) \, \xi \mathrm{d} s .
\end{equation}
The map $(x , \theta) \mapsto G (\theta) (x)$ is continuous on the compact set $\overline{\Omega} \times \Theta$,
hence uniformly continuous. Let $\varpi$ be its modulus of continuity, so that
$\lvert G (\theta') (x) - G (\theta) (x) \rvert \le \varpi (\lvert \theta' - \theta \rvert)$ for all $x \in \overline{\Omega}$
and $\theta , \theta' \in \Theta$, with $\varpi (t) \to 0$ as $t \to 0$. Then the integrand in
\eqref{eq:app-ftc} is bounded by $\varpi (s \lvert \xi \rvert) \lvert \xi \rvert \le \varpi (\lvert \xi \rvert) \lvert \xi \rvert$ for every
$x$, so
\begin{equation*}
\sup_{x \in \overline{\Omega}} \lvert F (\theta + \xi) (x) - F (\theta) (x) - G (\theta) (x) \, \xi \rvert \le \lvert \xi \rvert \, \varpi (\lvert \xi \rvert) = o (\lvert \xi \rvert) .
\end{equation*}
Hence $F$ is Fréchet differentiable at $\theta$ with derivative $G (\theta)$, and
$\theta \mapsto G (\theta)$ is continuous into the linear maps from $\mathcal{P}$ into
$C (\overline{\Omega})^{1 + d}$, since $\sup_{x} \lvert G (\theta') (x) - G (\theta) (x) \rvert \le \varpi (\lvert \theta' - \theta \rvert)$. The derivatives $\partial_{\theta}^{\alpha} \partial_{x}^{\beta} \mathcal{N}$ with
$\lvert \alpha \rvert \le k$ are continuous, so the argument applies $k$ times and $F$ is $C^{k}$ into
$C (\overline{\Omega})^{1 + d}$, that is, $\theta \mapsto \mathcal{N} (\cdot ; \theta)$ is $C^{k}$ into
$C^{1} (\overline{\Omega})$. Composition with the bounded linear map $\iota$ preserves this.
$\square$

The same argument applied to the derivatives $\partial_{\theta}^{\alpha} \partial_{x}^{\beta} \mathcal{N}$ with
$\lvert \alpha \rvert \le l$ and $\lvert \beta \rvert \le j$, which are continuous when $l + j \le k + 1$, shows
that $\theta \mapsto \mathcal{N} (\cdot ; \theta)$ is $C^{l}$ into $C^{j} (\overline{\Omega})$ whenever $l + j \le k + 1$.
Each derivative in $x$ required by the norm of $U$ costs one order of differentiability in
$\theta$. Into $C (\overline{\Omega})$, and hence into $L^{2} (\Omega)$, $\rho \in C^{k}$ suffices for a
$C^{k}$ map.